\documentclass[11pt]{article}
\usepackage[T1]{fontenc}
\usepackage[utf8]{inputenc}
\usepackage{lmodern,amsmath,amssymb,amsthm,mathtools}
\usepackage[a4paper,margin=28mm]{geometry}
\usepackage{booktabs,longtable,array,enumitem}
\usepackage{float}
\usepackage{xcolor}
\usepackage{needspace,etoolbox}
\usepackage{tikz}
\usetikzlibrary{decorations.markings}
\usepackage[numbers,sort&compress]{natbib}
\usepackage[hidelinks]{hyperref}
\newtheorem{theorem}{Theorem}[section]
\newtheorem{introtheorem}{Theorem}

\newcommand{\adjust}[1]{{#1}}
\newtheorem{lemma}[theorem]{Lemma}
\newtheorem{proposition}[theorem]{Proposition}
\newtheorem{corollary}[theorem]{Corollary}
\theoremstyle{definition}

\newcommand{\reserveTheoremSpace}[1]{\AtBeginEnvironment{#1}{\Needspace{5\baselineskip}}}
\forcsvlist{\reserveTheoremSpace}{theorem,lemma,proposition,corollary,example,remark}
\DeclareMathOperator{\Aut}{Aut}

\DeclareMathOperator{\Map}{Map}

\DeclareMathOperator{\ord}{ord}
\DeclareMathOperator{\hord}{hord}
\DeclareMathOperator{\rad}{rad}
\DeclareMathOperator{\lcm}{lcm}
\DeclareMathOperator{\Inn}{Inn}

\newcommand{\ovl}{\overline}

\newcommand{\sast}{{\hskip -1pt *}}

\setlist[enumerate]{label=\textup{(\arabic*)},leftmargin=*}
\numberwithin{equation}{section}
\allowdisplaybreaks[1]
\title{Orientably-regular Hamiltonian maps\\with multiple edges}
\author{Yuanyuan Li$^1$, So\v{n}a Pavl\'{i}kov\'{a}$^2$, Jozef \v{S}ir\'{a}\v{n}$^{2}$,\\ Yan Wang$^1$, Kai Yuan$^1$\\[1ex]
{\small$^1$ School of Mathematics and Information Science, Yantai University,  P.R.C.}\\
{\small$^2$ Department of Mathematics, Slovak University of Technology, Slovakia}}
\date{}

\begin{document}
\maketitle
\begin{abstract}
An orientably-regular map is a cellular embedding of a graph on an orientable surface, such that its  orientation-preserving automorphism group acts regularly on incident vertex-edge pairs. Such a map is Hamiltonian if every face boundary is a Hamiltonian cycle of its underlying graph. Based on a classification of orientably-regular Cayley maps for cyclic groups with simple underlying graphs, given by Conder and Tucker in 2014, we classify all orientably-regular Hamiltonian maps, allowing arbitrary edge-multiplicity in their underlying graphs.
\end{abstract}

%%%%%%%%%%%%%%%%%%%%%%%%%%%%%%%%%%%%%%%%%%%%%%%%%%%%%%%%%%%%%%%%%

\section{Introduction} \label{sec:introduction}

%%%%%%%%%%%%%%%%%%%%%%%%%%%%%%%%%%%%%%%%%%%%%%%%%%%%%%%%%%%%%%%%%

Although Hamiltonian graphs are undoubtedly important in both theory and applications, their relations to surface embeddings appear not to have been systematically investigated. Since every Hamiltonian graph with a specified Hamiltonian cycle can be cellularly embedded on some surface in such a way that the specified cycle bounds a face, it is more interesting to ask about graphs that admit a {\em Hamiltonian embedding}, that is, an embedding in which {\em every} face is bounded by a Hamiltonian cycle.
\smallskip

An obvious necessary (but not sufficient) condition for a graph to admit a Hamiltonian embedding is that every edge of the graph be contained in two Hamiltonian cycles, a property with a design-theoretic flavour. Indeed, early results on Hamiltonian embeddings have been proved by means of design-theoretic methods related to cycle systems, but, somewhat surprisingly, beginning with non-orientable surfaces.
\smallskip

Apparently the first construction of non-orientable Hamiltonian embeddings of complete graphs $K_n$ for even $n\ge 4$ goes back to Wei and Liu \cite{WL}, which was rectified and extended later by Ellingham and Stephens \cite{ESt1} to every $n\ge 6$. Parallel to \cite{ESt1}, Grannell, Griggs and \v{S}ir\'a\v{n} \cite{GGS07} gave a different construction of non-orientable Hamiltonian embeddings of $K_n$ for $n\ge 4$ and $n\not\equiv 2$ mod $3$, resulting in more than $c^n$ such embeddings for some constant $c>1$ as $n\to\infty$. Beyond complete graphs, non-orientable Hamiltonian embeddings of complete tripartite graphs $K_{n,n,n}$ for all $n\ge 2$ were constructed by Ellingham and Schroeder in \cite{ES12}.
\smallskip

Analogues of these constructions for orientable surfaces proved to be harder to obtain. A recursive construction by Ellingham and Stephens \cite{ESt2} furnishes orientable Hamiltonian embeddings of $K_n$ for $n=2^m+2$ and every $m\ge 3$. In a further series of two papers, combining techniques based on Latin squares \cite{ESc2} and voltage assignments \cite{ESc3}, Ellingham and Schroeder proved the existence of orientable Hamiltonian embeddings of $K_{n,n,n}$ for every $n\ge 3$. For still different types of graphs but rich on Hamiltonian cycles, existence of orientable Hamiltonian embeddings of $n$-dimensional hypercubes was established by Leyland \cite{Le} for every $n$ a power of $2$.
\smallskip

The aforementioned results, although based on design-theoretic and algebraic methods, do not necessarily yield embeddings exhibiting global symmetry, such as vertex- or arc-transitivity. Imposing additional symmetry requirements on Hamiltonian embeddings appears to make the problem harder on the one hand, but may open up room for application of group-theoretic methods developed in the study of embeddings with symmetries on the other hand. The two most frequently studied types of symmetry of embeddings are those exhibited by Cayley maps and regular maps, which we introduce next. For short, the term {\em map} will refer to an arbitrary cellular embedding of a (finite) graph on a compact surface, orientable or not.
\smallskip

A {\em Cayley map} is a map containing a subgroup $H$ of its map automorphism group, which acts regularly on the vertex set of the map; we then speak about a Cayley map {\em for the group} $H$. A map on an orientable surface is {\em orientably-regular} if the group of all its orientation-preserving automorphisms acts regularly on the set of arcs of the map. Similarly, a map on an arbitrary surface is {\em regular} if the group of all its automorphisms (regardless of preservation of orientation) acts regularly on the flag set of the map. (Up to exceptional cases not considered here, arcs and flags may be identified, respectively, with incident vertex-edge pairs and mutually incident vertex-edge-face triples.) As it turns out, an orientably-regular or a regular Hamiltonian map on $n$ vertices is automatically a Cayley map for the cyclic group $C_n$ of order $n$. This is  because (orientable) regularity automatically implies the existence of a cyclic subgroup of the automorphism group generated by a rotation about the centre of a face, which, for a face bounded by a Hamiltonian cycle of length $n$, means that $C_n$ acts regularly on the vertex set of the map.
\smallskip

In fact, regularity features in what appears to be the earliest result on Hamiltonian maps, which is a construction of orientably-regular Hamiltonian maps for complete bipartite graphs $K_{n,n}$ for $n\ge 2$, found by White \cite{Whi} and revisited later in terms of Cayley maps in \cite{SiSk} by \v{S}ir\'a\v{n} and \v{S}koviera.  Grannell, Griggs and Knor \cite{GGK} then showed that, up to isomorphism, on orientable surfaces there are only two such {\em regular} Hamiltonian maps if $n\equiv 0$ mod $8$, and a unique such {\em regular} map otherwise. As a curiosity, the complete graph $K_n$ has an orientably-regular Hamiltonian embedding only for $n=3$ by results of James and Jones \cite{JaJo}, and the only values of $n$ for which $K_n$ admits a non-orientable regular embedding are $4$ and $6$, as shown by Wilson \cite{Wil}. A construction of  {\em non-orientable} Hamiltonian Cayley maps of $K_n$ for the cyclic group $C_n$ of order $n$ was given by Abas \cite{A12} for every even $n\ge 8$; these, however, are not regular, by \cite{Wil}.
\smallskip

The main purpose of this article is to present a classification of Hamiltonian orientably-regular and regular Cayley maps on {\em orientable surfaces}. The classification will include maps formed by embedded {\em multigraphs}, that is, graphs containing multiple edges between a pair of adjacent vertices. Recall that in an orientably-regular map, all vertices have  necessarily the same valency, and every edge occurs with the same multiplicity; these parameters will be denoted $d$ and $t$ in what follows, and note that regularity also implies that $t\mid d$. We assume throughout that the number of vertices is at least three.
\smallskip

The reason for including maps with multiple edges into our consideration is that, in the census of orientably-regular maps on surfaces up to genus $300$ generated by Conder \cite{Co}, more than 88 per cent are such that either the map or its dual have an underlying graph containing multiple edges.
\smallskip

Orientably-regular maps with multiple edges appeared at least as early as a century ago in the pioneering work of Brahana \cite{Bra}, and reappeared a number of times, including the classical monograph by Coxeter and Moser on presentations of discrete groups~\cite{CoMo}. Full classifications, however, seem to be rare, and the two milestones here are a classification of all orientably-regular maps with multiple edges on at most $5$ vertices by Garbe \cite{Gar}, and a classification of orientably-regular and fully regular embeddings of cycles with multiple edges by Hu, Nedela, \v{S}koviera and Wang \cite{H+}, containing also numerous references to previous findings. While the focus in the latter two papers was on arbitrary multiplicity and not on a particular face length, the classifications allow one to extract all the cases when the corresponding embeddings are Hamiltonian. For completeness we also mention a recent classification of orientably-regular embeddings of complete multigraphs of order $n$ by Gy\"urki, Pavl\'ikov\'a and \v{S}ir\'a\v{n}~\cite{GPS}, but for $n\ge 4$ none of them happen to be Hamiltonian.
\smallskip

To state excerpts of our main results, which are strikingly different for maps with an odd and an even number of vertices, recall that for any integer $n\ge 2$ the {\em radical} of $n$, denoted by ${\rm rad}(n)$, is the product of all distinct primes appearing in the prime factorisation of $n$. 
\medskip

\begin{introtheorem}\label{thm:main}
Let $n$, $d$ and $t$ be integers such that $n$ is odd, $n\ge 3$,  $d\ge2$, $t\ge 1$, and $t\mid d$. Then, a  $d$-valent orientably-regular Hamiltonian map on $n$ vertices with edge multiplicity $t$ exists if and only if $t$ is odd, $d$ is an even divisor of $2n$, and there is a unit $r$ {\rm mod} $n$ of multiplicative order $d/t$ such that $r\equiv-1 \pmod{\rad(n)}$. 

Moreover, for such a given triple $(n,d,t)$, the pairwise non-isomorphic maps with these parameters are in a one-to-one correspondence with the residues $r$ {\rm mod} $n$ satisfying the above conditions.
\end{introtheorem}

\begin{introtheorem}\label{thm:main-even}
Let $n=2m$, $d$ and $t$ be integers such that $m\ge 2$, $d\ge2$, $t\ge1$, and $t\mid d$. Then, a $d$-valent orientably-regular Hamiltonian map on $n$ vertices with edge multiplicity $t$ exists if and only if there is a unit $r$ {\rm mod} $m$, represented by an integer $1\le r< m$, such that $r^2\equiv1\pmod {\rad(m)}$, $d/t =\min\{\,j>0\mid 1+r+\cdots+r^{j-1}\equiv 0 \pmod m\}$, and $\gcd(m,t)\mid r^2-1$.

Moreover, for such a triple $(n,d,t)$ and for $s=d/t$, the pairwise non-isomorphic maps with these parameters are in a one-to-one correspondence with pairs $(r,\beta)$ such that $r$ is as above and $\beta$ is a residue class {\rm mod} $t$ given as follows: if $s$ is odd, then $s=m$ and $\beta m \equiv 2r-2 \pmod t$, and if $s$ is even, then $\beta s/2\equiv r-1 \pmod{t/\Delta}$ for $\Delta = \gcd\{t, \beta, 2m/s\}$.
\end{introtheorem}

As it will turn out, every orientably-regular Hamiltonian map with edge multiplicity $t$ arises by a "$t$-fold inflation" of an orientably-regular {\em simple} Hamiltonian map, that is, a map with a simple underlying graph. Existence of such inflations, however, behaves in a strikingly different way depending on the parity of $n$. Indeed, for a fixed odd $n$, Theorem \ref{thm:main} allows only a bounded set of multiplicities. For a fixed even $n$, however, multiplicities in Theorem \ref{thm:main-even} may be unbounded, as follows from Theorem \ref{thm:even-inflation-existence} in Section \ref{sec:even} for every positive $t\equiv 1 \pmod m$ in the case when $r^2\equiv 1 \pmod m$. Both main results, Theorems \ref{thm:main} and \ref{thm:main-even}, will also be stated in a much more detailed form in terms of presentations of the corresponding map automorphism groups as Theorem \ref{thm:odd-inflation-classification} in Section \ref{sec:odd} and Theorem \ref{thm:even-classification} in Section \ref{sec:even}.
\smallskip

The paper is organized as follows. Section~\ref{sec:preliminaries} provides background on orientably-regular maps and the interplay between their quotients and inflations. In Section~\ref{sec:odd} we first determine the simple Hamiltonian maps of odd order and then classify their Hamiltonian inflations. Section~\ref{sec:even} contains the corresponding analysis for even order, which turns out to be much more challenging compared to the odd-order case. In the concluding Section~\ref{sec:conclusions} we discuss enumeration, automorphism groups, and chirality of Hamiltonian orientably-regular maps.

%%%%%%%%%%%%%%%%%%%%%%%%%%%%%%%%%%%%%%%%%%%%%%%%%%%%%%%%%%%%%%%%%%%%%%%%

\section{Orientably-regular maps and Cayley maps}\label{sec:preliminaries}

%%%%%%%%%%%%%%%%%%%%%%%%%%%%%%%%%%%%%%%%%%%%%%%%%%%%%%%%%%%%%%%%%%%%%%%%

We will assume familiarity with basic concepts related to maps on surfaces, as explained e.g. in \cite{Sir18}, and we will recall only a few notions to begin with. All surfaces appearing in this article are connected, compact and orientable, and all graphs are finite and allowed to contain multiple edges between pairs of adjacent vertices. A {\em map} $M$ is a cellular embedding of a connected graph on a surface; the latter two objects will be referred to as the {\em underlying graph} and the {\em carrier surface} of $M$. A map is {\em simple} if its underlying graph is simple, i.e., containing no multiple edges. As usual, every edge of a graph joining a pair of adjacent vertices will be identified with a pair of oppositely directed {\em arcs}.
\smallskip

Let $M$ be a map on a surface ${\cal S}$ with an underlying graph $\Gamma$. In algebraic terms, an {\em automorphism} of $M$ \adjust{induces a permutation} of the arc set ${\cal A}$ of $\Gamma$ which is itself an automorphism of $\Gamma$ and preserves face boundaries, that is, closed walks that bound faces of $M$. \adjust{The full automorphism group is understood through its action on flags; its orientation-preserving subgroup acts faithfully on arcs.} An automorphism of $M$ might or might not preserve orientation of ${\cal S}$. We will use the symbols $\Aut(M)$ and $\Aut^+(M)$, respectively, to denote the group of all automorphisms and the group of all {\em orientation-preserving} automorphisms of $M$.  Note that the latter is a subgroup of the former, of index at most $2$.
\smallskip

By connectedness of both $\Gamma$ and ${\cal S}$, the stabiliser of an arbitrary arc of $\Gamma$ in the group $G=\Aut^+(M)$ is trivial, meaning that $G$ is a semi-regular permutation group on ${\cal A}$ (or, equivalently, $G$ acts freely on ${\cal A}$\adjust{)}. If $G$ is also transitive on ${\cal A}$, then it is necessarily a regular permutation group on ${\cal A}$. In such a case the map $M$ is {\em orientably-regular}, allowing thus for the largest possible number of orientation-preserving automorphisms. If an orientably-regular map $M$ admits no  orientation-reversing automorphism, it is called {\em chiral}; in the opposite case $M$ is called {\em reflexible}, or {\em fully regular}, in which case $\Aut^+(M)$ is a subgroup of index $2$ in $\Aut(M)$.
\smallskip

In an orientably-regular map $M$, all vertices have the same valency, say, $d$, and all faces are bounded by closed \adjust{walks} of the same length, say, $\ell$. The map $M$ is then said to be of {\em type} $\{\ell,d\}$; curly brackets in this traditional notation go back to the German geometer Schl\"afli. In such a case, the edge multiplicity between an arbitrary pair of adjacent vertices is also a constant for $M$ and is a divisor of $d$.
\smallskip

We will now look at automorphisms of an orientably-regular map $M$ of type $\{\ell,d\}$ on a surface ${\cal S}$, which \adjust{we} will assume to be oriented clockwise for reference. Let $a$ be an arc of $M$, emanating from a vertex $v$. By the assumed symmetry of $M$, there is a unique automorphism $x\in \Aut^+(M)$ taking $a$ to its reverse, denoted $a^{-1}$, so that $(a)x=a^{-1}$. Locally, one may picture the action of $x$ on ${\cal S}$ as a `half-turn' about the midpoint of $a$, preserving the underlying graph and the faces of $M$. Likewise, there is a unique automorphism $y\in \Aut^+(M)$ taking the arc $a$ to the clockwise next arc $b=(a)y$ on ${\cal S}$ that emanates from the same vertex $v$. The action of $y$ may be seen as a $d$-fold clockwise rotation of the map $M$ about the vertex $v$. For the product $xy$ one then has $(a)xy = \adjust{(a^{-1})y = b^{-1}}$, so that $xy$ acts as an $\ell$-fold {\em anti}-clockwise rotation of $M$ about the `centre' of the face containing as part of its boundary the pair of consecutive arcs $b^-$ and $a$.
\smallskip

Regularity of $\Aut^+(M)$ on the arc set of $M$ then implies that the entire group $G=\Aut^+(M)$ is generated by $x$ and $y$ and admits a presentation of the form
\begin{equation}\label{eq:pres-xy}
G = \Aut^+(M) = \langle x,\,y\mid x^2,\,y^d,\,(xy)^\ell,\ldots \rangle
\end{equation}
For the same regularity reason one may identify the map $M$ with the {\em group $G$ presented in the form} \eqref{eq:pres-xy} in the way that arcs, edges, vertices and faces of $M$ may be identified, respectively, with elements of $G$ and (say) left cosets of the cyclic subgroups $\langle x\rangle \cong C_2$, $\langle y\rangle \cong C_d$ and $\langle xy\rangle \cong C_\ell$. Incidence between the elements of $M$, that is, between its arcs, vertices, edges and faces, is given simply by non-empty intersection of the corresponding cosets. The numbers of arcs, edges, vertices and faces of $M$ are, respectively, equal to $|G|$, $[G:\langle x\rangle]$, $[G:\langle y\rangle]$ and $[G:\langle xy\rangle]$. In particular, if the map has $n$ vertices, each of valency $d$, then the number of arcs, and hence the order of $G$, is equal to $|G|=dn$.
\smallskip

In what follows we make use of these facts and identify every orientably-regular map $M$ in this article with a presentation of $G=\Aut^+(M)=\langle x,y\rangle$ given in \eqref{eq:pres-xy}; to express this identification formally we will write $M=\Map(G;x,y)$. In this identification we always assume that $2$, $d$ and $\ell$ are {\em orders} of $x$, $y$ and $xy$ in $G$. Such an algebraic way of handling orientably-regular maps enables one to express their geometric and topological properties solely in group-theoretic terms. For example, two such maps $M_i=\Map(G_i;x_i,y_i)$ for $i=1,\,2$ are isomorphic if and only if there is a group isomorphism $G_1\to G_2$ taking the ordered pair $(x_1,y_1)$ to $(x_2,y_2)$. This means that map isomorphisms considered here preserve the orientation of the carrier surface of the map. We also add that an orientably-regular map $M = \Map(G;x,y)$ is reflexible if and only if $G$ admits an automorphism fixing $x$ and taking $y$ to $y^{-1}$. All this, and much more information about maps with high `level of symmetry', can be obtained e.g. from the survey \cite{Sir18}.
\smallskip

The objects of our study in this article are orientably-regular Hamiltonian maps, i.e., those in which every face is bounded by a Hamiltonian cycle in the underlying graph of the map. But this is in general {\em not} the same as assuming that an orientably-regular map on $n$ vertices is of type $\{\ell,d\}$ for $\ell=n$, which we show next.
\smallskip

To see this, take a face $F$ in such a map $M=\Map(G;x,y)$. Without loss of generality one may take for $F$ the face identified with the coset $1\langle xy\rangle = \langle z\rangle$ for $z=xy$, and assume that $|\langle z\rangle|=n$. Since vertices of $M$ are identified with the $|G|/d$ cosets $g\langle y\rangle$ for $g\in G$, the face $F$ contains every vertex of $M$ if and only if $\langle z\rangle \cap g\langle y \rangle \ne \emptyset$ for every $g\in G$. This is equivalent to every $g\in G$ being expressible as the product $y^iz^j$ for some $i\in \{0,1,\ldots, d-1\}$ and $j\in \{0,1,\ldots,n-1\}$. But for $G$ generated by $y$ and $z$, of assumed orders $d$ and $n$, and such that $|G|=dn$, the property that $G=\{y^iz^j\mid 0{\le}i{<}d,\  0{\le}j{<}n\}$ is equivalent to $G=\langle y\rangle \langle xy\rangle$, and for $|G|=dn$ it is also equivalent to $\langle y\rangle\cap \langle xy\rangle =1$. 
\smallskip

The last two conditions are trivially satisfied if the map $M$ is simple, which happens if and only if $\langle y\rangle$ is a core-free subgroup of $G$, that is, if no non-trivial subgroup of $\langle y\rangle$ is normal in $G$, cf. \cite{CT}. Thus, if an orientably-regular map on $n$ vertices and of type $\{\ell,d\}$ for $\ell=n$ is simple, then the map is Hamiltonian. The converse, however, does not hold in general. In fact, part of our goal is to classify orientably-regular maps with groups $G$ as in \eqref{eq:pres-xy} that are not simple but still Hamiltonian, in which case we will make sure that $G=\langle y\rangle \langle xy\rangle$.
\smallskip

Our analysis also implies that if an orientably-regular simple map $M= \Map(G;x,y)$ on $n$ vertices is Hamiltonian, then the subgroup $\langle xy\rangle$ of $G$, of order $n$, acts regularly on the vertex set of $M$. In general, a map $M$ on an orientable surface containing a subgroup $H < \Aut^+(M)$ acting regularly on the vertex set of $M$ is known as a {\em Cayley map} for the group $H$. A detailed theory of Cayley maps can be found in \cite{R+}, including orientably-regular and reflexible Cayley maps. With simple Hamiltonian orientably-regular maps on $n$ vertices the situation is even more specific, as these are (orientably-regular) Cayley maps for the {\em cyclic group} $C_n$ of order $n$.
\smallskip

A deep study of orientably-regular {\em simple} Cayley maps $M$ for a cyclic group of a given order $n$, including classification and enumeration of such maps, is available from \cite{CT}. The main results of \cite{CT}, however, are given in terms of presentations of automorphism groups $G=\Aut^+(M)$ of these maps, which  are {\em different} from presentations of the form \eqref{eq:pres-xy}. The reasons for this difference lie in the unusual complexity of the classification problem even for cyclic groups (the seemingly easiest one can think of). The presentations of \cite{CT} depend on $n$ and an extra parameter, $r$. The type $\{\ell,d\}$ of the resulting Cayley map for $C_n$ is then evaluated as a function of $n$ and $r$, which is not hard for odd $n$ but rather complicated (involving several number-theoretic conditions) and far from obvious for even $n$.
\smallskip

As it turns out, determination of which orientably-regular simple Cayley maps for $C_n$ described in \cite{CT} are Hamiltonian represents an interesting problem, and even more so is its extension to orientably-regular Cayley maps in which multiple edges are allowed. Both are the main concern of this article. For simple maps we build on the group presentations of \cite{CT} and give necessary and sufficient conditions for a simple orientably-regular Hamiltonian Cayley map on $n$ vertices and of a given valency to exist, and for each case we provide a description of such a map as $\Map(G;x,y)$ with a presentation of $G$ of the form given in \eqref{eq:pres-xy}. For maps with multiple edges we use a method to lift group presentations to presentations of their extensions. Foundations of this lifting method are well known and explained e.g. in \cite{John}; a recent application of the method to regular maps can be found in \cite{GPS}. Here we outline a summary tailored to automorphism groups of Hamiltonian orientably-regular maps.
\smallskip

For an integer $t>1$ let $M^{(t)} = \Map(G^{(t)};u,v)$ be a Hamiltonian orientably-regular map on $n$ vertices and of type $\{n,d\}$, with $G^{(t)}=\Aut^+(M^{(t)}) = \langle u,v \mid u^2,\,v^d,\,(uv)^n,\ldots \rangle$ presented as in \eqref{eq:pres-xy}, where $d=st$ and $t$ is the edge multiplicity in the map and in its underlying graph $\Gamma^{(t)}$. Compared with \eqref{eq:pres-xy}, the difference in the notation for $G^{(t)}$ is that the pair $(x,y)$ has been replaced with the pair $(u,v)$. But $u$, $v$ and $uv$ still represent automorphisms of $M^{(t)}$ which, for a fixed vertex, may be pictured (respectively) as a half-turn about the midpoint of an arc emanating from that vertex, a $d$-fold rotation about the fixed vertex, and an $n$-fold rotation about the centre of a face incident to both the arc and the vertex.
\smallskip

Since the automorphism $v$ acts cyclically on the $d=st$ arcs emanating from the fixed vertex of $M^{(t)}$, one may see that the power $v^s$ fixes not only this vertex but also all its neighbours, and by the assumed orientable regularity of the map one concludes that \adjust{$v^s$} fixes every vertex of the map, from which it follows that the group $N=\langle v^s\rangle$ is a normal subgroup of $G^{(t)}$. The orientably-regular quotient map $M=M^{(t)}/N$ then has a simple underlying graph $\Gamma = \Gamma^{(t)}/N$, of valency $s=d/t$, and the natural projection $M^{(t)}\to M$ induces a branched covering of the two maps, with branching index equal to $t$ at every vertex. Also, letting $G=G^{(t)}/N$ and $x=uN$, $y=vN$, the group $G\cong \Aut^+(M)$ for the quotient map $M$, of valency $s=d/t$ but still of face length $n$ and on $n$ vertices, is generated by $x$ and $y$ and has a presentation as in \eqref{eq:pres-xy}, which we write in the form
\begin{equation}\label{eq:quo}
G=\langle x,y\mid x^2,y^s,(xy)^n,{\rm Rels}\,\rangle
\end{equation}
where $\rm Rels$ is a finite collection of relators as words in $x$ and $y$.
\smallskip

In the reverse direction \adjust{one} would like to construct all such branched covers $M^{(t)}$ from a given map $M$,  called {\em $t$-inflations of $M$} in \cite{GPS}. This may be done by determining a feasible presentation of the group $G^{(t)} = \Aut^+(M^{(t)}\adjust{)}$ by lifting \eqref{eq:quo} with the help of an adaptation of Proposition 1 in Chapter 10 of \cite{John} to Hamiltonian regular maps. To describe the procedure, for every relator $R(x,y)\in {\rm Rels}$ in the presentation of $G$ we let $R(u,v)$ be the corresponding word in terms of the generators $u,\,v$ of \adjust{$G^{(t)}$}, obtained from $R(x,y)$ by substituting $u$ and $v$ for every occurrence of $x$ and $y$ in $R(x,y)$, respectively. By normality of $N=\langle v^s\rangle$ in $G^{(t)}$, in the group $G=G^{(t)}/N$ one has $R(u,v)N = R(uN,vN)= R(x,y)=1$, which implies that $R(u,v)\in N$, and so $R(u,v)=(v^s)^{e_R}$ for some integer $e_R$ depending on $R=R(x,y)\in {\rm Rels}$.

\begin{proposition}{\normalfont \cite[Ch.~10, Proposition~1, adapted]{John}}\label{prop:John}
The group $G^{(t)}=\Aut^+(M^{(t)})$ of orientation-preserving automorphisms of the Hamiltonian orientably-regular map $M^{(t)}$ with $n$ vertices and of valency $st$ is completely determined by a presentation of the form
\begin{equation}\label{eq:lift}
%\begin{split}
G^{(t)}=\langle u,v\mid u^2,\,v^{st},\,(uv)^n,\,uv^suv^{-\kappa s},\,R(u,v)\adjust{v^{-se_R}};\ 
R=R(x,y)\in{\rm Rels}\rangle
%\end{split}
\end{equation}
for some integers $e_R$ for $R\in {\rm Rels}$ and $\kappa$ such that $\kappa^2\equiv 1$ mod $t$, with $\kappa=1$ if the underlying graph for $M$ is not bipartite, and then $G^{(t)}$ is a central cyclic extension of $C_t$ by $G$.
\end{proposition}

In application of this method to construct $t$-inflations of orientably-regular maps, the non-trivial question that remains to be resolved is which choices of the exponents \adjust{$\kappa$} and $e_R$ mod $t$ result in a presentation of type \eqref{eq:lift} defining a group $G^{(t)}$ of order $t|G|$.
\smallskip

In contrast with Proposition \ref{prop:John} describing extensions of cyclic groups by automorphism groups of maps, in Section \ref{sec:even} we will need a fact related to a turn-around situation, that is, to extensions of map automorphism groups by cyclic groups.

\begin{proposition}[{\cite[Theorem~21.5]{humphreys1996}}]\label{prop:cyclic-extension}
Let $B$ be a finite group, let $s\ge2$, let $c\in B$, and let $\varphi\in\Aut(B)$. An extension of $B$ by a cyclic group $C_s=\langle vB \rangle$, where $v$ is such that $vbv^{-1}=\varphi(b)$ and $v^s=c$, exists if and only if $\varphi^s=\Inn(c)$ and $\varphi(c)=c$; the extension has order $s|B|$ and its elements are uniquely determined  as products $bv^j$ for $b\in B$ and $0\le j<s$.
\end{proposition}

%%%%%%%%%%%%%%%%%%%%%%%%%%%%%%%%%%%%%%%%%%%%%%%%%%%%%%%%%%%%%%%%%%%%%%%%%

\section{Hamiltonian maps with odd face length}\label{sec:odd}

%%%%%%%%%%%%%%%%%%%%%%%%%%%%%%%%%%%%%%%%%%%%%%%%%%%%%%%%%%%%%%%%%%%%%%%%%

We begin by considering orientably-regular Hamiltonian maps with an odd number of vertices. The underlying graph of such a map is not bipartite, so that by Proposition \ref{prop:John} the cyclic group associated with its  edge-multiplicity is a central subgroup of the group of all orientation-preserving automorphisms of the map. We first classify the corresponding simple maps and then apply lifting of presentations to describe the possible inflations and establish their existence. The main point in the latter argument is to prove that an extension derived by the method of Proposition \ref{prop:John} has a prescribed order.
\smallskip

For calculations in this and in subsequent sections it will be convenient to introduce a few useful facts. The multiplicative order of a unit $r$ mod $n$, that is, the smallest $j$ for which $r^j\equiv 1$ mod $n$, will be  denoted by $\ord(r\ {\rm mod}\ n)$. Also, for a unit $r$ mod $n$ we let the {\em half-order} of $r$ mod $n$, denoted by $\hord(r\ {\rm mod}\ n)$, be the smallest positive $i$ such that $r^i\equiv -1$ mod $n$ whenever such an $i$ exists; we will then call such an $r$ a {\em root of $-1$} mod $n$. Half-orders and orders are related by the following easily proved relationship: if $r$ is a root of $-1$ mod $n$ of half-order $i$, then the order of $r$ mod $n$ is $2i$. 
\smallskip

Given an integer $m\ge 2$ and a prime $p$, we let $\nu_p(m)$ denote the largest integer $j\ge 0$ such that $p^j \mid m$, with the convention that $\nu_p(0) = \infty$. If $\nu_p(m) = j>0$, we also write $p^j \mid\mid m$. It will be useful to have the following formal statement of a variant of the folklore Lifting-The-Exponent (LTE) lemma, which goes back to \cite{Lu,Ca}.

\begin{lemma}\label{lem:r-exp}
Let $r$ be a unit mod an odd prime $p$ and let $d_p=\ord(r\ {\rm mod}\ p)$. Then, for every $e\ge1$ one has
$\ord(r\ {\rm mod}\ p^e)=p^f d_p$ and $f=\max\{0,e-\nu_p(r^{d_p}-1)\}$. In particular, if $r\equiv-1\pmod p$ and $\delta=\min\{e,\nu_p(r+1)\}$, then $\hord(r\ {\rm mod}\ p^e)=p^{e-\delta}$ and $\ord(r\ {\rm mod}\ p^e)=2p^{e-\delta}$, and in this latter case the order of $r$ mod $p^e$ divides $2p^{e-1}$.
\end{lemma}

%%%%%%%%%%%%%%%%%%%%%%%%%%%%%%
\subsection{Simple Hamiltonian maps with odd face length}\label{subsec:simple-odd-class}
%%%%%%%%%%%%%%%%%%%%%%%%%%%%%%

In the classification results of \cite{CT} for simple orientably-regular Cayley maps of cyclic groups, a cyclic group of a given order is assumed to act regularly on the vertex set of the map, but the face length of the map differs from its number of vertices in general. Our aim is to study the situation with the extra condition that faces of the map are bounded by Hamiltonian cycles of the underlying graph, but allowing the graph to have multiple edges. 
\smallskip

For maps with an odd number of vertices, we begin with a characterisation of {\em simple} orientably-regular Hamiltonian maps.

\begin{theorem}\label{thm:n-odd}
Let $n$ be an odd number greater than $1$. There exists a simple Hamiltonian orientably-regular Cayley map on $n$ vertices and of valency $s<n$ if and only if $s\equiv2\pmod4$ and $s/2$ is the half-order of some integer $r$ modulo $n$ such that $r\equiv-1\pmod{\rad(n)}$. 
\end{theorem}

\begin{proof}
By \cite[Theorem 3.2(a)]{CT}, a simple orientably-regular \adjust{Cayley} map $M$ on $n$ vertices and of valency $s$ exists if and only if there is a root $r$ of $-1$ {\rm mod} $n$ of multiplicative order {\rm mod} $n$ equal to $s$. Moreover, it follows from \cite[Theorem 5.3]{CT} that such a map $M$ is Hamiltonian if and only if  $s\equiv 2$ mod $4$ and $\lcm\{s/2,n/c\}=n$, where $c$ is the largest divisor of $n$ coprime to $r+1$. Thus, to prove our statement it is sufficient to show that $\lcm\{s/2,n/c\}=n$ if and only if every prime divisor of $n$ divides $r+1$.
\smallskip

We begin by showing that, for $n$, $r$, $s$ and $c$ as above, $\lcm\{s/2,n/c\}=n$ implies that $r\equiv -1$ mod $\rad(n)$. With $s=2k$ for some odd $k\ge 1$ the condition $\lcm\{k,n/c\}=n$ implies that $k$ is a divisor of $n$. Let $S$ be the set of odd prime factors of $n$ and let $n=\prod_{p\in S} p^{e_p}$ be the prime factorisation of $n$. To simplify the notation, we let $q(p)= p^{e_p}$ in what follows. Since $k\mid n$, one has $k=\prod_{p\in S} p^{g_p}$, where $0\le g_p\le e_p$ for every $p\in S$.
\smallskip

We will use a consequence of the Chinese Remainder Theorem (CRT), by which the residue class $r$ {\rm mod} $n$ factors over $p\in S$ in the form $r\equiv r_p$ {\rm mod} $q(p)$, with $r_p$ relatively prime to $p$, and then the order of $r$ {\rm mod} $n$ (assumed here to be $2k$) is {\em equal} to the least common multiple of the orders of $r_p$ {\rm mod} $q(p)$, taken over all $p\in S$.
\smallskip

The argument will be based on two observations. First, let $T$ be the subset of $S$ consisting of the primes $p$ for which $g_p < e_p$. The condition $\lcm(k,n/c) = n$ then implies that no $p\in T$ can be a factor of $c$. But, by definition of $c$, this happens if and only if $p$ divides $r+1$; equivalently, $r\equiv -1$ {\rm mod} $p$ for every $p\in T$. \adjust{Let $f_p=\min\{e_p,\nu_p(r+1)\}$, with $\nu_p(0)=\infty$.} By Lemma \ref{lem:r-exp} applied to half-orders one has $r^h\equiv -1$ {\rm mod} $q(p)$ for $h=p^{e_p-f_p}$, a divisor of $p^{e_p-1}$. Then, for every $p\in T$, the order of $r$ mod $q(p)$ for $q(p) = p^{e_p}$ is a divisor of $2p^{e_p{-}1}$.
\smallskip

The second observation is that, in fact, $T=S$. Indeed, suppose that $p\in S{\setminus}T$, that is, $p$ is such that $g_p=e_p$, and let $p'$ be the largest prime in $S {\setminus} T$ with this property. By CRT, the order $2k = 2\prod_{p\in S} p^{g_p}$ of $r$ {\rm mod} $n$ must be a divisor of $\lcm(\ell_T,\ell_{S{\setminus}T})$, where $\ell_T$ and $\ell_{S{\setminus}T}$ denote the least common multiple of the orders of $r_p$ {\rm mod} $q(p)$ taken, respectively, over all $p\in T$ and all $p\in S{\setminus}T$. In particular, the prime power \adjust{$q(p') = (p')^{e_{p'}}$} must also be a divisor of $\lcm(\ell_T,\ell_{S{\setminus}T})$. But by our first observation the orders of $r_p$ {\rm mod} $q(p)$ for $p\in T$ are divisors of $2p^{e_p{-}1}$, so that every odd prime factor of $\ell_T$ is distinct from $p'\notin T$, and hence $p'$ does not divide $\ell_T$. On the other hand, by Euler's theorem, for every $p\in S{\setminus}T$ the order of $r_p$ {\rm mod} $q(p)$ is a divisor of $\varphi(q(p)) = p^{e_p-1}(p-1)$. By maximality of $p'$, however, none of the numbers $\varphi(q(p))$ for $p\in S{\setminus}T$ is divisible by $q(p')$.
\smallskip

The equality $T=S$ translates to the fact that $r\equiv -1$ {\rm mod} $p$ for every $p\in S$. By CRT this means that $r\equiv -1$ {\rm mod} $\rad(n)$, completing the first part of the proof.
\smallskip

To prove the converse, let $r\equiv -1$ {\rm mod} $\rad(n)$ for some odd $n$, which means that $r\equiv -1$ {\rm mod} $p$ for every $p\in S$. \adjust{Letting $f_p=\min\{e_p,\nu_p(r+1)\}$ as in the first part of the proof,} Lemma \ref{lem:r-exp} implies that the quantity $s(p)=p^{e_p-f_p}$ is the half-order of $r$ {\rm mod} $q(p)$, with $s(p) \mid p^{e_p-1}$. But then, letting $k = \prod_{p\in S} s(p)$, one also has $r^k\equiv -1$ {\rm mod} $q(p)$, and by CRT one eventually obtains $r^k\equiv -1$ {\rm mod} $n = \prod_{p\in S} q(p)$. It follows that $k$ (a divisor of $n$) is the half-order of $r$ {\rm mod} $n$, so that  $s=2k$ is the order of $r$ {\rm mod} $n$, and hence the valency of the map $M$. Moreover, as $k\mid n$ and the condition $r\equiv -1$ {\rm mod} $p$ for every $p\in S$ implies that $c=1$, it follows that the face length $\lcm(k,n/c)$ of $M$ evaluates to $n$, as expected.
\end{proof}

Realising that for odd $n$ and every (odd) prime divisor $p$ of $n$ the condition $r\equiv-1\pmod p$ allows for $p^{e_p-1}$ residue classes mod $p^{e_p}\Vert n$ as solutions, one has an immediate consequence of Theorem \ref{thm:n-odd} for the number of maps and occurrence of their valencies $s$; the latter follows from the way the proof of Theorem \ref{thm:n-odd} where it was found that  $s=2\prod_{p\mid n}p^{g_p}$ for exponents $g_p$ such that $0\le g_p\le e_p-1$. Recall that, as stated in Section \ref{sec:preliminaries}, isomorphism of maps is always understood in the orientation-preserving sense.

\begin{corollary}\label{cor:odd-enum-simp}
For odd $n>1$, the number of pairwise non-isomorphic simple orientably-regular Hamiltonian maps on $n$ vertices is equal to $n/\rad(n)$, and the set of their valencies is exactly $\{2j;\ j\ {\rm a\ divisor\ of}\ n/{\rm rad}(n)\}$. \hfill $\Box$
\end{corollary}

%%%%%%%%%%%%%%%%%%%%%%%%%%%%%%
\subsection{Parameters of a lifted presentation}\label{subsec:odd-inflations}
%%%%%%%%%%%%%%%%%%%%%%%%%%%%%%

In Theorem \ref{thm:n-odd} we characterised the pairs $(n,s)$ for odd $n>1$ for which there exists a simple Hamiltonian orientably-regular map of type $\{n,s\}$. In order to extend this to maps that are not necessarily simple we need to consider presentations of automorphism groups of such maps. From \cite[Theorems 3.2(a) and 5.3]{CT} adapted to the case when the face boundaries are Hamiltonian cycles it follows that the automorphism group $G$ of a simple orientably-regular Hamiltonian map on $n$ vertices for odd $n>1$ admits a presentation of the form
\begin{equation}\label{eq:n-odd-yz}
G = \langle y,z\mid y^s,\, z^n,\, yzy^{-1}z^{-r}\,\rangle \cong C_n\rtimes C_s\ ,
\end{equation}
for some root $r$ of $-1$ {\rm mod} $n$ such that the order of $r$ {\rm mod} $n$ is equal to $s$ (with $s/2$  odd), where $\langle y\rangle\cong C_s$ and $\langle z\rangle\cong C_n$ are cyclic groups of order $s$ and $n$, and the order of $G$ is $ns$. Rewriting \eqref{eq:n-odd-yz} in terms of generators $x = zy^{-s/2}$ (which may be checked to be an involution) and $y$ (of order $s$) as in the presentation \eqref{eq:pres-xy}, one obtains an equivalent presentation
\begin{equation}\label{eq:n-odd-xy} G = \langle x,y\mid x^2,\,y^s,\, (xy)^n,\,(xy^{s/2})^n,\, y(xy^{s/2})y^{-1}(xy^{s/2})^{-r}  \rangle \ .
\end{equation}
We emphasise that the relators $x^2$ and $(xy)^n$ are consequences of the remaining three relators appearing in \eqref{eq:n-odd-xy}, resulting by rewriting the three relators in \eqref{eq:n-odd-yz}.
\smallskip

Our next aim is to clarify under which condition for a given $t>1$ there exists a $t$-inflation of the simple Hamiltonian orientably-regular map $M = \Map(G;x,y)$ with the group $G=\Aut^+(M)$ defined by \eqref{eq:n-odd-xy}, and we will do so by applying Proposition \ref{prop:John} to $M$. Comparing \eqref{eq:n-odd-xy} with the presentation \eqref{eq:quo} which one needs for applying the lifting procedure, here one has ${\rm Rels} = \{y(xy^{s/2})y^{-1}(xy^{s/2})^{-r},\,(xy^{s/2})^n \}$. Proposition \ref{prop:John} then implies that every
orientably-regular $t$-inflation $M^{(t)}$of $M$, on $n$ vertices and with valency $st$ and face length $n$, has its automorphism group $G^{(t)}=\Aut^+(M^{(t)})$ presented in the form
\begin{equation}\label{eq:G(n,r;t)}
G^{(t)} = \langle u,v\mid u^2,\,v^{st},\,(uv)^n,\,[u,v^s],\, v(uv^{s/2})v^{-1} (uv^{s/2})^{-r} v^{-se},\, (uv^{s/2})^nv^{-sf}\, \rangle
\end{equation}
for some integers $e,f\in \{0,1,\ldots,t{-}1\}$, where the last two relators are obtained from the set ${\rm Rels}$ of \eqref{eq:n-odd-xy} as described in the explanation following the presentation \eqref{eq:lift}. In what follows we will {\em assume} that $st$ is the order of $v$ in \eqref{eq:G(n,r;t)}, so that $|G^{(t)}|=nst = t|G|$, and determine $e$ and $f$. Note that $\kappa=1$ in \eqref{eq:lift}, because $n$ is odd and the map is not bipartite.
\smallskip

\begin{proposition}\label{prop:e1f0}
Let $n$ be odd and let $r$ be an integer such that $r\equiv -1$ {\rm mod} $\rad(n)$ and $r^{s/2}\equiv -1$ {\rm mod} $n$, where $s\equiv 2$ {\rm mod} $4$ is the order of $r$ {\rm mod} $n$. If $M^{(t)}$ is an orientably-regular Hamiltonian Cayley map for a cyclic group of odd order $n$, valency $st$ and edge multiplicity $t$, with simple quotient determined by $r$, then the group $G^{(t)}$ of its orientation-preserving automorphisms has a presentation of the form
\begin{equation}\label{eq:G(gf0)}
G^{(t)} = \langle u,v\mid u^2,\,v^{st},\,(uv)^n,\,[u,v^s],\, (uv^{s/2})^n,\, v(uv^{s/2})v^{-1} (uv^{s/2})^{-r} v^{-s}\, \rangle
\end{equation}
where $t$ is such that $st\mid 2n$. Moreover, $(G^{(t)})' = \langle [u,v^{s/2}] \rangle \cong C_n$ and $G^{(t)} = (G^{(t)})'\rtimes \langle v\rangle$.
\end{proposition}

\begin{proof} 
Let $H=G^{(t)}$, let $N=\langle v^s\rangle\cong C_t$, and let $G=H/N$. The group $H$ given by~\eqref{eq:G(n,r;t)}  is a central extension of $N$ by $G$. By a result of~\cite{Sch} on central extensions and commutator subgroups, applied to our situation, the Schur multiplier of the group $G$ maps onto $N\cap H'$. But since in the group $G$ for $n$ odd and $r\equiv-1\pmod{\rad(n)}$ one has $\gcd(n,r-1)=1$, it follows from~\cite{BT} that the Schur multiplier of $G$ is trivial, and hence $N\cap H'=\{1\}$. From the known relationship $G'=(H/N)'\cong H'/(H'\cap N)$ one then has $G'\cong H'$, and since $G'= \langle xy^{s/2}\rangle = \langle [x,y^{s/2}] \rangle \cong C_n$ by~\cite{CT} it follows that $H'\cong C_n$ as well, so that $|H/H'|=st$; one then also has $H'\cap \langle v\rangle = 1$ and $H = H'\rtimes \langle v\rangle$. 
\smallskip

To obtain a presentation of the abelianisation $H/H'$ in terms of the generators $\ovl u=uH'$ and $\ovl v=vH'$, observe that oddness of $n$ and $\ord(u)=2$ imply that $1=(\ovl u\ovl v)^n=\ovl u(\ovl v)^n$, that is,
$\ovl{u} =(\ovl{v})^n$, which shows that $H/H'=\langle\ovl v\rangle$. But we saw earlier that $H/H'$ has order
$st$, and since $(\ovl v)^{st}$ is a relator in $H/H'$ one concludes that $H/H'=\langle\ovl v\mid(\ovl v)^{st}\rangle\cong C_{st}$.
\smallskip

We continue by deriving a few divisibility conditions implied by the presentation~\eqref{eq:G(n,r;t)} of $H=G^{(t)}$ and the induced presentation $H/H'=\langle\ovl v\mid(\ovl v)^{st}\rangle\cong C_{st}$. From 
$\ovl{u} =(\ovl{v})^n$ one has $1=(\ovl u)^2=(\ovl v)^{2n}$, and since the order of $\ovl v$ in $H/H'$ is $st$ it follows that $st\mid2n$. In particular, as both $s/2$ and $n$ are odd, it follows that $t$ is odd as well. Further, the relator $(uv^{s/2})^nv^{-sf}$ from~\eqref{eq:G(n,r;t)} translates in $H/H'$ to $\ovl u(\ovl v)^{ns/2-fs}$, so that $1=(\ovl u)^2=(\ovl v)^{2fs-ns}$. By the same token as before this shows that $st\mid(2fs-ns)$, that is, $t\mid(2f-n)$. But since $t$ is odd and divides $n$ one has $t\mid f$, and as
$f\in\{0,1,\ldots,t-1\}$ it follows that $f=0$. The remaining relator appearing in~\eqref{eq:G(n,r;t)} 
projects to $\ovl z^{\,1-r}=\ovl v^{\,se}$, where $\ovl z=(uv^{s/2})H'$. Since $\ovl z^{\,2}=\ovl v^{\,s}$, taking the square gives $\ovl v^{\,s(1-r)}=\ovl v^{\,2se}$. Thus $st\mid(2es+(r-1)s)$ and hence
$t\mid\bigl(2(e{-}1)+(r{+}1)\bigr)$.
\smallskip

Let us now return to our notation $n=\prod_{p\in S}p^{e_p}$ for a prime factorisation of $n$, introduced in the proof of Theorem~\ref{thm:n-odd}. In that proof we saw that the value of $s$, equal to the valency of the simple orientably-regular Hamiltonian map $M$, was given by $s=2k$ for $k=\prod_{p\in S}p^{e_p-f_p}$, where $f_p=\min \{e_p,\nu_p(r+1)\}$. The condition $st\mid2n$ derived in the previous paragraph then implies that $t\mid \prod_{p\in S}p^{f_p}$. But from $r\equiv-1\pmod{p^{f_p}}$ one concludes with the help of CRT that $r+1$ is a multiple of $\prod_{p\in S}p^{f_p}$. In particular, it follows that $t\mid r+1$, and the condition that $t$ is a divisor of $2(e{-}1)+(r{+}1)$ then implies that one has \adjust{$e\equiv1\pmod t$} in the presentation \eqref{eq:G(n,r;t)}. \end{proof}

%%%%%%%%%%%%%%%%%%%%%%%%%%%%%%%%%%%%%%%%%
\subsection{Existence, classification and isomorphism}\label{subsec:odd-construction}
%%%%%%%%%%%%%%%%%%%%%%%%%%%%%%%%%%%%%%%%%

To make sure that the order of the group $G^{(t)}$ from Proposition \ref{prop:e1f0} defined by the presentation \eqref{eq:G(gf0)} is $nst$ without assuming that the order of $v$ is $st$, we first do it for a presentation in which the face relator is absent, and then show that this relator is a consequence of the remaining ones.

\begin{proposition}\label{prop:odd-cyclic-construction}
Let $n>1$ be odd and let $r$ be an integer such that $r\equiv-1\pmod{\rad(n)}$ and $r^{s/2}\equiv-1\pmod n$, where $s\equiv2\pmod4$ is the order of $r$ modulo $n$. Further, suppose that $t$ is an odd positive integer such that $st\mid2n$. Then the group $G^*$ given by the presentation 
\begin{equation}\label{eq:odd-Gstar}
 G^*=\langle v,\,z\mid v^{st},\,z^n,\,[v^s,z],\,vzv^{-1}z^{-r}v^{-s}\rangle
\end{equation}
has order $nst$, and its generators $v$ and $z$ have orders $st$ and $n$, respectively. Moreover, letting  $u=zv^{-s/2}$, one has $u^2=(uv)^n=1$.
\end{proposition}

\begin{proof}
We begin by recalling that the arguments used in the proof of Theorem~\ref{thm:n-odd}, which were based \emph{only} on divisibility assumptions on $n$, $r$, $s$ and $t$. It may be checked that these arguments also imply that $t\mid r+1$, and, in particular, that $t\mid n$. \smallskip
\smallskip

Consider the presentation~\eqref{eq:odd-Gstar} of the group $G^*$ which, still with no assumptions on its order,
has quotient by $\langle v^s\rangle$ isomorphic to the metacyclic group $B=\langle y,z\mid y^s,z^n,yzy^{-1}z^{-r} \rangle\cong C_n\rtimes C_s$ of known order $ns$. From the last relator in~\eqref{eq:odd-Gstar} combined with $[v^s,z]=1$ it follows that for every pair $i,j$ of nonnegative integers one has $v^jz^iv^{-j} =z^{ir^j} v^{isR_j}$, where $R_0=0$ and $R_j=1+r+\cdots+r^{j-1}$ for $j\ge 1$. Letting $i=1$, $j=s$, recalling that $t\mid r+1$, and observing that for even $s$ one has $t\mid R_s$, the equation $v^jz^iv^{-j} =z^{ir^j} v^{isR_j}$ with the help of $v^{st}=1$ reduces to $z=z^{r^s}$, which is compatible with the relator $z^n$ in~\eqref{eq:odd-Gstar} because of the assumption that $n\mid r^s-1$. We will subsequently show that the orders of $G^*$, $z$ and $v$ are, respectively, \emph{equal} to $nst$, $n$ and $st$.
\smallskip

Central extensions of a finite cyclic group $A$ by a finite group $B$ are known to be parametrised by (equivalence classes of) $2$-cocycles in the second cohomology group $H^2(B,A)$, where $A$ is considered as a module with a trivial $B$-action, cf.~\cite[Theorems~6.6.3 and~6.6.7]{W}.
In what follows we let $v_{\sast}=v^s$ and we will construct a suitable $2$-cocycle in $H^2(B,A)$ for our groups
$A=\langle v_{\sast}\mid v_{\sast}^t\rangle\cong C_t$ and $B\cong C_n\rtimes C_s$. This will imply that the group $G^*$ defined by~\eqref{eq:odd-Gstar} is indeed a central extension of the cyclic group $A$ of order \emph{equal} to $t$ by the metacyclic group $B$ of order $ns$.
\smallskip

Every element of the metacyclic group $B$ can be uniquely represented as a product $z^iy^j$ for $i\in\{0,1, \ldots,n-1\}$ and $j\in\{0,1,\ldots,s-1\}$. Let $c:B\times B\to A$ be a function defined by letting
\begin{equation}\label{eq:odd-derived-cocycle}
 c(z^iy^j,z^{i'}y^\ell)
   =v_{\sast}^{\,i'R_j+\lfloor(j+\ell)/s\rfloor}.
\end{equation}
Here the exponents on $y$ are represented by their least nonnegative residues modulo $s$, so that $c(1,\alpha) =c(\alpha,1)=1$. Letting $\alpha=z^iy^j$, $\beta=z^{i'}y^\ell$ and h$\gamma=z^{i''}y^o$, one may verify (in the form of a tedious but routine exercise) that the function $c$ satisfies the $2$-cocycle condition \cite[Theorem~6.6.7]{W}, which, in our multiplicative notation, reads
\[
 c(\alpha,\beta)c(\alpha\beta,\gamma)
   =c(\alpha,\beta\gamma)c(\beta,\gamma).
\]
We continue by introducing a product of a pair of elements of the \emph{set} $B\times A$ as follows: for elements $\alpha,\beta\in B$ such that $\alpha=z^iy^j$ and $\beta=z^{i'}y^\ell$, with $i,i'\in\{0,1,\ldots,n-1\}$ and $j,\ell\in\{0,1,\ldots,s-1\}$, and for $a,b\in\{0,1,\ldots,t-1\}$, we let
\[
 (\alpha,v_{\sast}^a)(\beta,v_{\sast}^b)
   =(\alpha\beta,c(\alpha,\beta)v_{\sast}^{a+b}).
\]
It then follows from~\cite[Theorems~6.6.3 and~6.6.7]{W} that this product turns the \emph{set} $B\times A$ into a group of order $nst$, which is isomorphic to a central extension of $A$ by $B$ and is, at the same time, isomorphic to the group $G^*$ given by~\eqref{eq:odd-Gstar}, with generators $v$ and $z$ of orders $st$ and $n$, respectively. In this group, taking $z=(z,1)$ and $v=(y,1)$ in \eqref{eq:odd-derived-cocycle} gives
$v^s=(1,v_{\sast})$ and $vzv^{-1}=z^rv_{\sast}$. It follows that $z$ and $v$ have orders exactly $n$ and $st$;  they generate the constructed group and fulfil all the relators in~\eqref{eq:odd-Gstar}, so that $G^*$ projects onto the constructed group, of order $nst$. Conversely, the relators in~\eqref{eq:odd-Gstar} can be converted to products  $z^iv^j$ with $0\le i<n$ and $0\le j<st$, and hence they define a group of order at most $nst$. 
\smallskip

One thus concludes that $|G^*|=nst$, and recalling the earlier notation $R_j = 1 + r + \cdots + r^{j-1}$ ($j\ge 1$) with $R_0=0$, multiplication in $G^*$ in terms of words in the generators $z$ and $v$ is given by
\begin{equation}\label{eq:odd-explicit-product}
 (z^iv^j)(z^{i'}v^\ell)
   =z^{i+i'r^j}v^{j+\ell+si'R_j}\ ,
\end{equation}
where exponents at $z$ and $v$ are reduced mod $n$ and $st$, respectively. In particular, letting $k=s/2$ and $u=zv^{-k}$, in $G^*$ one has $u^2=v_{\sast}^{-1}z(v^kzv^{-k})=z^{1+r^k} v_{\sast}^{R_k-1}=1$, because $r^k\equiv-1\pmod n$, and odd $k$ with $r\equiv-1\pmod t$ give $R_k\equiv1\pmod t$. It remains to verify validity of the face relator in $G^*$. Since $k+1$ is even, one has $R_{k+1}\equiv0\pmod t$ and $v^{k+1}zv^{-(k+1)} =z^{r^{k+1}}$; note also that $uv=zv^{k+1}v_{\sast}^{-1}$. With help of these relations it is straightforward to verify that 
\[
 (uv)^n=z^{\sigma}v^{(k+1)n}v_{\sast}^{-n}\ , \ \ {\rm where} \ \ \sigma = 1 + r^{k{+}1} + \cdots + r^{(n{-}1)(k{+}1)}\ .
\]
But from $r^{k+1}\equiv1\pmod{\rad(n)}$ one obtains $n\mid \sigma$, and the remaining two factors in the expansion of $(uv)^n$ are trivial because $t\mid n$ and $st=2kt\mid(k+1)n$. This gives $(uv)^n=1$ and completes 
the proof.
\end{proof}

In Section~\ref{sec:preliminaries} we saw that a necessary and sufficient condition for the group $G^{(t)}=\langle u,v\rangle$ with presentation~\eqref{eq:G(gf0)} to generate a Hamiltonian map is that $\langle v\rangle\cap\langle uv\rangle=1$. This is satisfied in our case, as one may check by applying the natural projection $G^{(t)}\to G$ given by $(u,v)\mapsto(x,y)$ and using the facts that $\langle y\rangle\cap\langle xy\rangle=1$ due to simplicity of the map $M$, and that the orders of $uv$ and $xy$ are both equal to $n$. Thus the group $G{(t)}$ defines a Hamiltonian map, as expected.
\smallskip

We may now sum up our findings from this and the previous subsections in the form of a statement which is an extended version of Theorem \ref{thm:main} from the Introduction.

\begin{theorem}\label{thm:odd-inflation-classification}
Let $n$, $d$ and $t$ be integers such that $n$ is odd, $n\ge 3$,  $d\ge2$, $t\ge 1$, and $t\mid d$. Then, a  $d$-valent orientably-regular Hamiltonian map on $n$ vertices with edge multiplicity $t$ exists if and only if $t$ is odd, $d$ is an even divisor of $2n$, and there is a unit $r$ {\rm mod} $n$ of multiplicative order $d/t$ such that $r\equiv-1 \pmod{\rad(n)}$. For $s=d/t$ the group $G^{(t)}$ of orientation-preserving automorphisms of such a map admits a presentation in the form
\[ G^{(t)} = \langle u,v\mid u^2,\,v^{st},\,(uv)^n,\,[u,v^s],\, (uv^{s/2})^n,\, v(uv^{s/2})v^{-1} (uv^{s/2})^{-r} v^{-s}\, \rangle \]
with $|G^{(t)}|=nst$ and with $v$ and $uv$ having order $st$ and $n$. Moreover, for every triple $(n,d,t)$ as above and each such $r$ the map $M^{(t)}=\Map(G^{(t)};u,v)$ is, up to isomorphism, a unique $t$-inflation of the simple Hamiltonian map $M = \Map(G;x,y)$ of type $\{n,s\}$, with $G$ given by \eqref{eq:n-odd-xy}.
\end{theorem}

\begin{proof}
Taking into account the material in this and the previous subsection it only remains to address the uniqueness of the map $M^{(t)}=\Map(G^{(t)};u,v)$. By the enumeration result of \cite{CT} for odd $n$ and simple maps and by Theorem \ref{thm:n-odd}, isomorphism classes of pairwise non-isomorphic simple Hamiltonian orientably-regular maps on $n$ vertices are in a one-to-one correspondence with roots $r$ mod $n$ of order $s\equiv2\pmod4$ such that $r^{s/2}\equiv-1\pmod n$ and $r\equiv-1\pmod{\rad(n)}$. For fixed $n$, $d$ and $t$, uniqueness of $M^{(t)}$ for every odd positive $t$ such that $d=st\mid2n$ follows from uniqueness of the values of $e=1$ and $f=0$ determined in Proposition \ref{prop:e1f0}. Conversely, every $t$-inflation of $M=\Map(G;x,y)$ would have to have vertex kernel and its simple quotient isomorphic to $C_t$ and $M$, hence preserving $r$ and $t$. Distinct pairs $(r,t)$ therefore yield non-isomorphic maps.
\end{proof}

For odd $n$, uniqueness of inflation for each $t$ such that $st\mid 2n$ yields an enumeration formula in the case  when multiple edges are allowed. Let $\tau(n)$ and $\omega(n)$ denote, respectively, the number of divisors of $n$ and the number of distinct prime divisors of $n$. 

\begin{corollary}\label{cor:odd-total}
If $n>1$ is odd, the number ${\rm Ham}(n)$ of pairwise non-isomorphic orientably-regular Hamiltonian maps on $n$ vertices and with multiple edges allowed is equal to 
\begin{equation}\label{eq:odd-total}
{\rm Ham}(n)=\sum_{\substack{r\bmod n\\r\equiv-1\ (\mathrm{mod}\ \rad(n))}}
       \tau\!\left(\frac{2n}{\ord(r\ {\rm mod}\ n)}\right) 
 =\prod_{p^e\parallel n}\left(2p^{e-1}+\frac{p^{e-1}-1}{p-1}\right).
\end{equation}
In particular, one has ${\rm Ham}(n)=2^{\omega(n)}$ if $n$ is square-free.
\end{corollary}

\begin{proof}
Fix a residue $r$ with $\ord(r\ {\rm mod}\ n)= s =2k$. Theorem~\ref{thm:odd-inflation-classification} permits precisely the multiplicities $t\mid n/k$, giving the sum in~\eqref{eq:odd-total}. For a prime power $p^e\Vert n$, there are $\varphi(p^j)$ residues congruent to $-1$ modulo $p$ and having order $2p^j$, where $0\le j\le e-1$ and $\varphi(1)=1$. Their contribution to the sum over multiplicities is
\[
 \sum_{j=0}^{e-1}\varphi(p^j)(e-j+1)
 =2p^{e-1}+\frac{p^{e-1}-1}{p-1}.
\]
The equality follows by substituting $\varphi(p^j)=p^j-p^{j-1}$ for $j\ge1$ and cancelling consecutive terms. Since both the local choices of $r$ and the divisors of $n/k$ separate over distinct primes, the rest is a consequence of CRT.
\end{proof}

%%%%%%%%%%%%%%%%%%%%%%%%%%%%%%%%%%%%%%%%%%%%%%%%%%%%%%%%%%%%%%%%%%%

\section{Hamiltonian maps with even face length}\label{sec:even}

%%%%%%%%%%%%%%%%%%%%%%%%%%%%%%%%%%%%%%%%%%%%%%%%%%%%%%%%%%%%%%%%%%%

The classification of simple orientably-regular Cayley maps for cyclic groups given in \cite{CT} is more tricky for maps with an even number of vertices. We recall again that in \cite{CT} a cyclic group of a given order is assumed to act regularly on the vertex set of a map the face length of which may be different from the number of vertices of the map. Here we require the faces to be Hamiltonian cycles but allow multiple edges in the maps, and in this section we focus on maps with an even number of vertices.

%%%%%%%%%%%%%%%%%%%%%%%%%%%%%%
\subsection{Simple Hamiltonian maps with even face length}\label{subsec:simple-even-class}
%%%%%%%%%%%%%%%%%%%%%%%%%%%%%%

We begin with a characterisation of orientably-regular simple Hamiltonian maps that avoids group presentations, but its statement for even parity of face length is strikingly different from that of \ref{thm:n-odd}.

\begin{theorem}\label{thm:simple-even-class}
Let $n=2m$ for $m\ge2$. There exists a simple Hamiltonian orientably-regular Cayley map on $n$ vertices and of valency $s<n$ if and only if $s$ is the smallest positive integer $i$ such that $m\mid  1 + r + \cdots +r^{i-1}$ for some unit $r$ {\rm mod} $m$ satisfying $r^2\equiv 1\pmod{{\rm rad}(m)}$.
\end{theorem}

\begin{proof}
Let $M$ be a simple orientably-regular Cayley map on $n=2m$ vertices for $m\ge2$, with no assumption on the face length $\ell$ of $M$ yet. From Theorems~5.1 and~5.4(a),(b) of~\cite{CT} it follows that the existence of such a map $M$ is equivalent with the existence of a unit $r$ modulo $m$ with the following property. Let $b=b(r)$ be the largest positive divisor of $m$ relatively prime to $r-1$. If $b=1$, the valency $s$ of $M$ is equal to $m$,
independently of the parity of $m$, unless $4\mid m$ and $r\equiv3\pmod4$. In all the remaining cases, the half-order $k$ of $r$ modulo $b$ turns out to be relatively prime to $m/b$ for every $b\ge1$ (note that $k=1$ if $b=1$). The valency $s$ of $M$ is then given by $s=2km/(2^fb)$, with $2^f$ being the largest power of $2$ dividing $m$ such that $2^f\mid r+1$ (and then $2k\mid s$). 
\smallskip

It what follows we denote this dependence of $s$ on the involved parameters by $s=s(m,r,b,k,f)$. The face length $\ell$ of $M$ is, by \cite[Theorem~5.5]{CT}, given as follows. If $s$ is odd, which happens only if $s=m$ for $b=1$, then $\ell=2m$; if $s$ is even, then $\ell=2\,\lcm\{s/2,m/c\}$, where $c$ is the largest divisor of $m$ relatively prime to $r^2-1$.
\smallskip

Thus, if $s$ is odd, that is, when $m$ is odd and $s=m$ with $b=1$, then by definition of $b$ every (odd) prime divisor of $m$ must divide $r-1$, so that $r\equiv1\pmod{\rad(m)}$ and hence $c=1$, while the map $M$ for $s=m$ is automatically Hamiltonian ($\ell=2m$). One has the same conclusion if $b=1$ for even $m$, because then $s=m$ unless $f\ge2$, in which case $s=m/2^{f-1}$, but in both situations one also has $\ell=2\,\lcm\{s/2,m/c\}=2m$ if and only if $c=1$. Therefore, to prove our theorem it suffices to show that, for $b>1$ and $s=2km/(2^fb)$, the face length $\ell=2\,\lcm\{s/2,m/c\}$ is equal to $2m$ if and only if $c=1$ and $s\mid2m$. But one may check that $s=2km/(2^fb)$ divides $2m$ if and only if $k$ is a divisor of $2^fb$. We will proceed by proving that
$\lcm\{s/2,m/c\}=m$ if and only if $c=1$ and $k\mid b$.
\smallskip

Assume first that $\lcm\{s/2,m/c\}=m$ for $s=2km/(2^fb)$, and suppose that $c>1$, so that there is an odd prime divisor $p$ of $c$ such that $p$ divides neither $r-1$ nor $r+1$. Choose $p$ to be the largest such prime divisor of $c$. If $e=\nu_p(c)$, $e\ge1$, then also $e=\nu_p(m)$, and from $m=\lcm\{s/2,m/c\}$ it follows that the factor of $p^e$ missing in the prime factorisation of $m/c$ must appear in $s/2$, and so one must have $\nu_p(s/2)= \nu_p(s)=e$. But by the definition of $b$ one sees that $\nu_p(b)$ is also equal to $e$, and the form of $s$ then in turn implies that $e=\nu_p(k)$ as well.
\smallskip

On the other hand, by CRT, the order $2k=\ord(r\ {\rm mod}\ b)$ is the least common multiple of the orders
of $r$ mod the exact prime-power divisors $q^a$ of $b$. If $q\mid r+1$, by Lemma~\ref{lem:r-exp} this local order divides $2q^{a-1}$, which is not divisible by $p$. If $q\nmid r+1$, then $q\mid c$, and hence $q\le p$ by our choice of $p$. Euler's theorem bounds the local order by $q^{a-1}(q-1)$. But for $q<p$ this number is not divisible by $p$, and for $q=p$ its $p$-part is at most $p^{e-1}$. Thus the least common multiple cannot
be divisible by $p^e$, contradicting $\nu_p(k)=e$. It follows that $c=1$, that is, $r^2\equiv 1\pmod{{\rm rad}(m)}$, and we will show that $k\mid b$.
\smallskip

As now we have $c=1$, the only prime divisors of $m$ are those dividing $r\pm1$, and so, by definition of $b$, every prime divisor of $b$ divides $r+1$. If $r$ is even, from the fact that $r$ is a unit mod $m$ one concludes that both $m$ and $b$ must be odd, and if $r$ is odd, then $b$ must be odd by its definition, so that $b$ is odd for every unit $r$ modulo $m$. For each $q^a\parallel b$, letting $a_q=\min\{a,\nu_q(r+1)\}$ the half-order of $r$ mod $q^a$ is equal to $q^{a-a_q}$ by Lemma \ref{lem:r-exp}. Since these half-orders are odd powers of distinct primes, their least common multiple is the product of the half-orders $q^{a-a_q}$, taken over all the exact divisors $q^a\parallel b$. Applying CRT one sees that this product is the half-order of $r$ mod $b$, which is $k$ by our assumptions. In particular, $k$ is odd, $k\mid b$, and, moreover, $\gcd(k,m/b)=1$.
\smallskip

For the converse, assume that $c=1$. The previous calculation gives $k\mid b$. If $b=1$ and $m$ is odd, then $s=m$ and $\ell=2m$. Otherwise, with $j=2^fb/k$ and $s=2m/j$ the number $j$ is an integer dividing $m$, and $2^f\mid m/b$. Hence $s$ is even and $s/2=m/j$ is a divisor of $m$, giving $\ell=2\,\lcm \{s/2,m\}=2m$, as expected. Since $M$ was assumed to be a simple map, from $\ell=2m$ it follows that $M$ is Hamiltonian.  
\smallskip

It remains to prove that the dependence of $s=s(m,r,b,k,f)$ given at the beginning of this proof is equivalent to $s$ being the least positive $i$ such that $m\mid  1 + r + \cdots +r^{i-1}$.
\smallskip

Suppose $s=s(m,r,b,k,f)$ and let $R_i = 1+r+\cdots+r^{i-1}$ for $i\ge 1$. By CRT, the property that $m\mid R_i$ is equivalent to $p^e\mid R_i$ for every prime $p$ in the prime factorisation of $m$ such that $p^e \mid\mid m$. By $r^2\equiv 1$ mod ${\rm rad}(m)$, every odd prime divisor $p$ of $m$ divides exactly one of $r-1$ and $r+1$, and so $b$ is always odd and comprises all prime-power factors of $m$ involving primes dividing $r+1$ unless $b=1$ (and then $k=1$). Letting $e\ge 0$ be such that $2^{e} \mid\mid m$, one may write $m$ as a product of three pairwise coprime factors in the form $m=b\,m_0\,2^{e}$, where $m_0$ is the odd part of $m/b$. If $r=1$, one has $m\mid R_i$ if and only if $m\mid i$, and in what follows we will assume that $r\ne 1$.
\smallskip

The condition $m\mid R_i$ is then equivalent to $\nu_p(r^i-1) \ge \nu_p(d) + \nu_p(r-1)$ for every $d\in \{b,m_0,2^e\}$ and every prime $p\mid d$. But it may be checked that if $b>1$, our assumptions on $b$ imply that $2k$ is necessarily the {\em order} of $r$ mod $b$, and since $\nu_p(r-1)=0$ for $p\mid b$, the previous inequality reduces to $\nu_p(r^i-1) \ge \nu_p(b)$, showing that $b\mid R_i$ if and only if $2k\mid i$ when $b>1$; if $b=1$, this condition is vacuous. For powers of odd prime divisors $p$ of $r-1$ appearing in the prime factorisation of $m_0$, the inequality $\nu_p(r^i-1) \ge \nu_p(m_0) + \nu_p(r-1)$ together with the equation $\nu_p(r^i-1) = \nu_p(i) + \nu_p(r-1)$ coming from the LTE lemma imply that $\nu_p(m_0)\le \nu_p(i)$, which means that $m_0\mid R_i$ if and only if $m_0\mid i$.
\smallskip

To determine the contribution of the last factor, $d=2^{e}$, we omit trivialities when $e=0$ and assume that $e\ge 1$, in which case $r$ must be odd. Since $R_i\equiv i\pmod2$, divisibility by $2^e$ requires $i$ to be even. For $p=2$ the requirement that $d$ be a divisor of $R_i$ is still equivalent to $\nu_2(r^i-1) \ge \nu_2(d) + \nu_2(r-1) = e + \nu_2(r-1)$. The LTE lemma for $p=2$ is, however, a bit more complex and asserts that $\nu_2(r^i-1) = \nu_2(r-1) + \nu_2(r+1) +\nu_2(i)-1$. Combining this with the inequality $e + \nu_2(r-1)\le \nu_2(r^i-1)$ implies that $2^{e} \mid R_i$ if and only if $i$ is even and $\nu_2(i) \ge e+1- \nu_2(r+1)$. For $r\equiv 1$ mod $4$ this reduces to $2^{e} \mid i$. If $r\equiv 3$ mod $4$, for even $i$ the last inequality is automatically satisfied if $e=1$, while for $e\ge 2$ the observation that $i$ is now even (due to $\nu_2 (r-1) =1$) enables one to strengthen that inequality to $\nu_2(i) \ge {\rm max}\{1,\,e+1- \nu_2(r+1)\}$. Recalling the parameter $f$ and writing it in the form $f={\rm min}\{e,\,\nu_2(r+1)\}$, one may check that our findings about the factor $2^e$ may be summed up by stating, for $e\ge 1$, that $2^{e} \mid R_i$ if and only if $2^{\,e-f+1}\mid i$.
\smallskip

Combining the contributions of the three factors $d\in \{b,\,m_0,\,2^e\}$ to divisibility of $R_i$ by $m$ one sees that if $e\ge 1$, for the smallest $i_0$ among all positive integers $i$ with $m\mid R_i$ one has $i_0 = \lcm\{ 2k,\,m_0,\,2^{\,e-f+1}\}$; for $e=0$ one has $i_0=2km_0$ if $b>1$, and $i_0=m_0=m$ if $b=1$. Early on we have mentioned that $k$ is relatively prime to $m/b$ and hence also to $m_0$. It follows that $i_0= 2km_0$ if $e=0$ and $b>1$, while $i_0 = 2k\,m_0\, 2^{\,e-f}$ if $e\ge 1$. But this implies that $i_0=s=s(m,r,b,k,f)$ in all the cases considered; indeed, this is trivial if $e=0$, and for $e\ge 1$ with $m_0=m/(2^eb)$ one obtains $i_0=2km_02^{\,e-f} = 2km/(2^fb) = s$.
\smallskip

Conversely, if an integer $s$ determined by $s=s(m,r,b,k,f)$ has the property that $m\mid R_s$, then by the previous arguments $s$ is the smallest $i$ with the property that $m\mid R_i$. This completes the proof. 
\end{proof}

To mimic the outline of Subsection \ref{subsec:odd-construction} we state an analogue of Corollary \ref{cor:odd-total} for the number of simple orientably-regular Hamiltonian maps on an even number of vertices and for their valencies, as a direct consequence of Theorem \ref{thm:simple-even-class} and its proof.

\begin{corollary}\label{cor:even-enum-simp} 
Let $n=2m>2$ and let $m=2^e\prod p^{e_p}$, the product ranging over the $\chi$ distinct odd prime divisors $p$ of $m$. The number ${\rm Ham}(2m)$ of pairwise non-isomorphic simple orientably-regular Hamiltonian maps on $2m$ vertices is then equal to $2^{\chi+\max(e-1,0)}\prod p^{e_p-1}$. For even $n=2m>2$ and $r\in \{1,2,\ldots,m\}$ such that $r^2\equiv 1\pmod{{\rad}(m)}$, the possible valencies $s$ are given by $s= {\rm min}\{\,i; \ m\mid R_i\}$; every such $s$ divides $2m$, is odd if and only if $m$ is odd and $r\equiv1\pmod{\rad(m)}$, and $s=m$ if $r\equiv1\pmod m$. \hfill $\Box$
\end{corollary}

%%%%%%%%%%%%%%%%%%%%%%%%%%%%%%%%%%%%
\subsection{Lifting the presentation}\label{subsec:even-lifting}
%%%%%%%%%%%%%%%%%%%%%%%%%%%%%%%%%%%%

Theorem~\ref{thm:simple-even-class} gives a characterisation of the pairs $(n,s)$ for even \adjust{$n\ge4$} for which there exists a simple Hamiltonian orientably-regular map of type $\{n,s\}$. To extend this to maps with multiple edges by lifting one again needs to deal with presentations of the corresponding map automorphism groups. In the forthcoming presentations, for elements $a,b$ of a group we will use $b^a=aba^{-1}$ and $[a,b]=aba^{-1}b^{-1}$ to denote the $a$-conjugate of $b$ and the commutator of $a$ and $b$, respectively.
\smallskip

In the case when face boundaries are Hamiltonian cycles, by~\cite[Theorems~3.2(b) and~5.1]{CT} the group $G$ of all orientation-preserving automorphisms of a simple orientably-regular Hamiltonian map on $n$ vertices for even
$n=2m \ge 4$ has a presentation
\begin{equation}\label{eq:pres-even}
G=\langle x,y\mid x^2,\,y^s,\,(xy)^{2m},\,[x,y]^m,\,[x,y]^y[x,y]^{-r}\rangle \cong D_m\rtimes C_s,
\end{equation} 
with $s$ as in the statement of Theorem \ref{thm:simple-even-class}, and where $\langle y\rangle\cong C_s$ and
the group $\langle x,[x,y]\rangle$ is isomorphic to a dihedral group of degree $m$ and order $2m$; note that $(x[x,y])^2 =1$. Also, by \cite[Theorems~3.2(b)]{CT} the parameter $s$ is also the order of the automorphism of $D_m\cong \langle x,[x,y]\rangle$ induced by conjugation by $y$. We have included the relator $(xy)^{2m}$ in this presentation, although by \cite[Theorem~5.5]{CT} and Theorem \ref{thm:simple-even-class} this relator is a consequence of the remaining relators appearing in~\eqref{eq:pres-even}.
\smallskip

Our aim is to identify conditions guaranteeing, for a given $t>1$, the existence of a $t$-inflation of the simple Hamiltonian orientably-regular map $M=\Map(G;x,y)$ with an even number of vertices and with the group $G= \Aut^+(M)$ as in \eqref{eq:pres-even}. The set Rels of relators to which the lifting procedure is to be applied is now ${\rm Rels}=\{[x,y]^m,\,[x,y]^y[x,y]^{-r}\}$. By Proposition~\ref{prop:John}, for every orientably-regular $t$-inflation $M^{(t)}$ of $M$, on $n=2m$ vertices and of valency $st$ and face length $2m$, the group $G^{(t)}= \Aut^+(M^{(t)})$ of its orientation-preserving automorphisms is generated by two elements, say, $u$ and $v$ which, in the natural epimorphism $G^{(t)}\to G$, project onto $x$ and $y$. The defining relations for $G^{(t)}$ comprise the obvious $u^2 = v^{st} = (uv)^{2m} = 1$ together with $(v^s)^u = v^{\kappa s}$ for $\kappa^2\equiv 1$ mod $t$, and the additional relations derived from the two relators in the set Rel, which, using $v_\sast = v^s$ as before, may be written in the form $[u,v]^m= (v_\sast)^\alpha$ and $[u,v]^v = (v_\sast)^\beta [u,v]^r$ for some $\alpha$ and $\beta$ mod $t$. Note that one automatically has $(u[u,v])^2 =1$.
\smallskip

These relations imply a useful consequence which we derive separately from the structure of the group $H=G^{(t)}$ and its normal subgroup $C_t\cong N = \langle v_\sast\rangle\,\triangleleft\,H$. Namely, the quotient $H/C_H(N)$ of $H$ by the centraliser $C_H(N)$ embeds in $\Aut(N)$, which is an Abelian group. One then has $1 = (H/C_H(N))' \cong  H'/(H'\cap C_H(N))$ and so $H'\le C_H(N)$, which means that $[u,v]$ commutes with $v_\sast$, so that $[[u,v],v_\sast]=1$. Adding this to the discussion in the previous paragraph and using $w=[u,v]$ we conclude that $G^{(t)}$ admits a presentation of the form
\begin{equation}\label{eq:Gt}
G^{(t)}=\langle u,v\mid u^2,\,v_\sast^t,\,(uv)^{2m},\,[w,v_\sast],\,(v_\sast)^uv_\sast^{-\kappa},\, w^mv_\sast^{-\alpha},\,w^vw^{-r}v_\sast^{-\beta} \rangle,
\end{equation}
where and $\alpha$, $\beta$ and $\kappa$ are residue classes mod $t$, with $\kappa^2\equiv1\pmod t$; recall again the automatic relator $(uw)^2$, equivalent to $w^u = w^{-1}$, which we chose to omit from \eqref{eq:Gt}. 
\smallskip

Since the group $\langle v_\sast\rangle \cong C_t$ is a normal subgroup of $G^{(t)}$ and the corresponding quotient is isomorphic go $G$ defined by \eqref{eq:pres-even} of known order $2ms$, the order of $G^{(t)}$ is a {\em divisor} of $2mst$. Assuming that the order of $G^{(t)}$ is \emph{equal} to $2mst$, which is equivalent to assuming that the order of $v_\sast$ is equal to $t$, we first establish several dependencies between the parameters appearing in the lifted presentation \eqref{eq:Gt}. For the statement, recall that we have used $R_i = 1+r+\cdots +r^{i{-}1}$ for $i\ge 1$, with $R_0=0$, and for $i\ge 1$ let $S_i= 1 + r^2 + \cdots + r^{2(i{-}1)}$,  $P_i= R_0 + R_1 + \cdots + R_{i-1}$ and $T_{i} = S_0 + S_1 + \cdots + S_{i{-}1}$, again with $S_0= P_0 = T_0 = 0$. From the proof of Theorem \ref{thm:simple-even-class} one has $s\mid 2m$ and $m\mid R_s$, and it is straightforward to show that $m\mid S_m$.

\begin{proposition}\label{prop:even-necessary}
If a group $G{(t)}$ defined by a presentation of the form \eqref{eq:Gt} has order $2mst$, then the following divisibility conditions {\rm (D1) -- (D5)} hold:
\smallskip

{\rm (D1)} \ \ $t \mid (\kappa+1)\alpha$,
\smallskip

{\rm (D2)} \ \ $t \mid (\kappa+1)\beta$,
\smallskip

{\rm (D3)} \ \ $t\mid \alpha (r-1) + \beta m$,
\smallskip

{\rm (D4)} \ \ $t\mid \alpha R_s/m + \beta P_s + 1-\kappa$,
\smallskip

{\rm (D5)} \ \ $t\mid \alpha S_m/m + \beta (r+1)T_{m} + 2m/s$. 
\end{proposition}

\begin{proof} 
Since $w^u=w^{-1}$, from the relations $w^m = v_\sast^\alpha$ and $(v_\sast)^u = v_\sast^{\kappa}$ one has  $v_\sast^{-\alpha} = w^{-m} = (w^m)^u = (v_\sast^\alpha)^u = v_\sast^{\kappa\alpha}$; the condition (D1) now follows from the assumption that $v_\sast$ has order $t$. Conjugating $w^m = v_\sast^\alpha$ by $v$ and using $w^v = w^rv_\sast^{\beta}$ gives $v_\sast^\alpha = (w^m)^v = (w^r)^mv_\sast^{\beta m} = v_\sast^{\alpha r} v_\sast^{\beta m}$, implying (D3). Further, a $u$-conjugate of the relation $w^rv_\sast^{\beta} = w^v$ yields
$w^{-r}v_\sast^{\kappa\beta} =  (w^rv_\sast^{\beta})^u = (w^v)^u = (uv)w(uv)^{-1} = (wv)w^{-1}(wv)^{-1} = (w^{-v})^w =  (w^{-r}v_\sast^{-\beta})^w = w^{-r}v_\sast^{-\beta}$; comparing the leftmost and rightmost sides of this calculation proves (D2).
\smallskip

From $w^v = w^rv_\sast^{\beta}$ one obtains by induction that $w^{v^i} = w^{r^i}v_\sast^{\beta R_i}$. We now calculate $(wv)^s$ in two ways. On the one hand, using the just established relation, from $(wv)^s = ww^vw^{v^2}\cdots w^{v^{s{-}1}}v^s$ one obtains 
\begin{equation}\label{eq:vw-s}
(wv)^s = w^{R_s}v_\sast^{\beta P_s}v^s = v_\sast^\gamma,\ \  {\rm where}\ \ \gamma = {\alpha R_s/m + \beta P_s+1}\ .
\end{equation}
On the other hand, $(wv)^s = (v^u)^s = v_\sast^\kappa$, and comparing the two results gives (D4). For the last part we use the relator $1=(uv)^{2m}$. From $(uv)^2 = wv^2$ one may derive by induction that $1=(uv)^{2m} = (wv^2)^m = w^{S_m} v_\sast^{\beta (r{+}1)T_{m}}v^{2m}$. Applying $w^{S_m} = (w^m)^{S_m/m}= v_\sast^{\alpha S_m/m}$ and $v^{2m}=v_\sast^{2m/s}$ to the right-hand side of the chain of  equations obtained by induction one finally arrives at (D5). \end{proof}

Observe that letting $\kappa=1$, conditions (D1) and (D2) together with the right-hand side of (D5) multiplied by $2$ give: 

\begin{corollary}\label{cor:even-general-central-bound}
If $\kappa \equiv1\pmod t$ in Proposition \ref{prop:even-necessary}, then $st\mid 4m$. \hfill $\Box$
\end{corollary}

The divisibility conditions (D3), (D4) and (D5) from Proposition \ref{prop:even-necessary} need more explanation. The positive integer $r$ in (D3) represents, in fact, a residue class mod $m$, while the integers $\alpha$ and $\beta$ represents residue classes mod $t$. But one may check that if $r$, $\alpha$ and $\beta$ are {\em integers} satisfying (D3), then letting $r'= r+\theta m$ one has the same kind of divisibility condition $t\mid (r'-1)\alpha + m\beta'$ for $\beta'= \beta -\theta \alpha$, but note that $\beta'$ may not be congruent to $\beta$ mod $t$. A similar caution applies to (D4) and (D5); for their correct evaluation one has to take a fixed $r$ for which $r^2\equiv 1$ mod $\rad(m)$, say, such that $1\le r\le m$, then evaluate the right-hand sides of the divisibility conditions for {\em integer} values of the remaining parameters, and consider divisibility by $t$ (or, equivalently, residue class mod $t$) as the last operation. It follows that `mixing the moduli' $m$ and $t$ will lead to no clashes under this precaution if one keeps in mind that the congruence classes of the remaining parameters mod $t$ may depend on a chosen representative $r$ for a congruence class mod $m$.
\smallskip

To emphasise what may happen if this precaution is not taken into account, consider the integers $(\alpha R_s +  \beta m P_s)/m$ and $(\alpha S_m+\beta m(r+1)T_{m})/m$ appearing in (D4) and (D5). Here, the numerators in these two fractions are congruent to $\alpha s$ and $\alpha m$ mod $t$, respectively, independently of the chosen residue class $r$ mod $m$. Indeed, this may be easily verified using (D3) and the obvious identities $(r-1)P_s = R_s-s$ and $(r-1)(r+1)T_{m} = S_m-m$. This, however, does not allow one to `cancel' $m$ in the two fractions, for reasons explained in the previous paragraph. Neither does this lead to any immediate simplification of the conditions (D4) and (D5) because $t$ and $m$ may have non-trivial common divisors in general. As we shall see, simplifications are possible, but they are far from trivial and we will deal with this issue in the forthcoming subsections.

%%%%%%%%%%%%%%%%%%%%%%%%%%%%%%%%%%%%%%%%%
\subsection{Existence}\label{subsec:even-existence}
%%%%%%%%%%%%%%%%%%%%%%%%%%%%%%%%%%%%%%%%%

As the next step we show that, under the divisibility conditions (D1) -- (D5) of Proposition \ref{prop:even-necessary}, a group with defining presentation of the form \eqref{eq:Gt} has the expected order, namely, $2mst$. To avoid confusion, for elements of the group to be constructed we will use symbols different from those appearing in \eqref{eq:Gt}.
\smallskip

The subgroup $\langle w, v_\sast\rangle$ of $G^{(t)}$ is clearly Abelian, an in our construction we therefore begin with the Abelian group $A$ determined by the presentation
\begin{equation}\label{eq:pres-J}
J=\langle c\, d\mid d^{\,t},\, [c,d], \, c^md^{-\alpha}\rangle.
\end{equation}
Since $C_t \cong\langle d\rangle,\triangleleft\,J$ and $J/\langle d\rangle\cong C_m$, one has $|J|=mt$. The assignment $c\mapsto c^rd^{\,\beta}$, $d\mapsto d$ extends to an automorphism $\vartheta$ of $J$ because it preserves the three defining relators of $J$, the third one owing to the condition (D3). An evaluation of $\vartheta^{\,s}$ gives $\vartheta^{\,s}(c) =c^{r^s}d^{\,\beta R_s} =c\,d^{\,\gamma}$, where, due to $c^m=d^{\,\alpha}$ and $m\mid r^s-1$, one has $\gamma = \alpha(r^s-1)/m+\beta R_s = (\alpha(r-1)+\beta m)R_s/m \equiv 0$ mod $t$ because of (D3). It follows that $\vartheta^{\,s}$ is the identity on $J$. This allows one to construct an extension $K$ of $J$ of the form $K = J\langle b\rangle$, where $b^{\,s} = d$ and $c^b = \vartheta(c)$; note that then $\vartheta(z) = z^b$ for every $z\in J$ and by Proposition \ref{prop:cyclic-extension} one has $|K|=mst$. It follows that $K$ is defined by
\begin{equation}\label{eq:pres-K}
K = \langle b,\,c,\,d \mid d^{\,t},\, [c,d], \, c^md^{-\alpha},\, b^{\,s}d^{-1},\, c^b c^{-r}d^{-\beta}\rangle.
\end{equation}

Next, we show that under the conditions (D1) -- (D4) of Proposition \ref{prop:even-necessary} the assignment $\theta:\ \{b,c,d\}\to K$ given by $\theta(b) = cb$, $\theta(c) =  c^{-1}$ and $\theta(d) = d^{\,\kappa}$ extends to an automorphism of $K$. To do so it is sufficient to demonstrate that (D1) -- (D4) imply preservation of all relators in the presentation \eqref{eq:pres-K}.
\smallskip

Preservation of the relation $c^m = d^\alpha$ follows from $(\theta(c))^m = c^{-m} = d^{-\alpha}=d^{\,\kappa \alpha} =(\theta(d))^\alpha$, with (D1) used on powers of $d$. For the relation $b^{\,s}=d$ we use the last relator in \eqref{eq:pres-K} in combination with the equation \eqref{eq:vw-s} in which $v$, $w$ and $v_\sast$ are replaced, respectively,  with $b$, $c$ and $d$ (the validity of such a modification is easily checked). Preservation of $b^{\,s}=d$ is then justified by $(\theta(b))^s=(cb)^s= d^{\,\gamma}$, where $\gamma = \alpha R_s/m +\beta P_s+1$ by the described modification of \eqref{eq:vw-s}, and since $\gamma \equiv \kappa$ mod $t$ by (D4) one obtains $(\theta(b))^s = d^{\,\kappa} =\theta(d)$. The relation $c^b = c^{r}d^{\,\beta}$ is preserved as well, as a consequence of (D2) used in the middle of the calculation $\theta(b)\theta(c)\theta(b)^{-1} =c^{-r}d^{-\beta} =c^{-r}d^{\,\kappa\beta} =\theta(c)^r\theta(d)^\beta$. The remaining relators $d^{\,t}$ and $[c,d]$ are clearly preserved by $\theta$ as well.
\smallskip

This all implies that the mapping $\theta$ extends to a group homomorphism $K\to K$, which we still denote by $\theta$. But observe also that $\theta^{\,2}(c)=c$, $\theta^{\,2}(b)=c^{-1}(cb)=b$ and $\theta^{\,2}(d) =d^{\,\kappa^2}=d$, which shows that $\theta$ is an automorphism of the group $K$ satisfying $\theta^{\,2}=1$.
\smallskip

Last, consider the split extension $L=K\rtimes\langle a\rangle \cong K\rtimes\, C_2$ with $a^2=1$ and a homomorphism $\langle a\rangle \to \Aut(K)$ given by $a\mapsto \theta$, in which $\theta$ acts on $K$ by conjugation by $a$. One then has $|L|=2|K| = 2mst$, with $[a,b]=\theta(b)b^{-1}=c$ and $b^{\,s}=d$. Observe, moreover, that the derivation of the identity $(uv)^{2m} =  v_\sast^{\,\delta}$ for $\delta = \alpha S_m/m + \beta (r+1)T_{m} + 2m/s$ from Proposition \ref{prop:even-necessary} can be mimicked with $u,v,w,v_\sast$ replaced, respectively, with $a,b,c,d$. It follows that $(ab)^{2m} =  d^{\,\delta}$, but by (D5) one has $\delta\equiv 0$ mod $t$, so that $(ab)^{2m}=1$.
\smallskip

Using the fact that in $L$ the automorphism $\theta$ of $K$ acts as a conjugation by $a$, the three defining equations for $\theta$ introduced earlier, that is, $\theta(b) = cb$, $\theta(c) =  c^{-1}$ and $\theta(d) = d^\kappa$, translate to $b^a =cb$, $c^a = c^{-1}$ and $d^{\,a} = d^{\,\kappa}$ with $d=b^{\,s}$, which are, respectively, equivalent to $[a,b]=c$, $(a[a,b])^2=1$ (which holds automatically), and $(b^{\,s})^a = b^{\,\kappa s}$. Consequently, letting $c=[a,b]$ and $d=b^{\,s}$, the group $L$ is defined by the presentation
\begin{equation}\label{eq:pres-L}
L=\langle a,b\mid a^2,\,d^{\,t},\,(ab)^{2m},\,[c,d],\,d^{\,a}d^{-\kappa},\, c^md^{-\alpha},\, c^b c^{-r} d^{-\beta}\rangle\ ,
\end{equation}
which is identical with the presentation of the group $G^{(t)}$ given in \eqref{eq:Gt} when the ordered quadruple $(a,b,c,d)$ with $c=[a,b]$ and $d=b^{\,s}$ is identified with the ordered quadruple $(u,v,w,v_\sast)$ with $w= [u,v]$ and $v_\sast = v^{\,s}$. This proves the existence of $G^{(t)}$ of order $2mst$ assuming the divisibility conditions (D1) -- (D5), and, of course, maintaining that $r^2\equiv 1$ mod ${\rm rad}(m)$ and $\kappa^2 \equiv 1$ mod $t$. We have thus proved:

\begin{proposition}\label{thm:even-sub-main}
A group $G{(t)}$ defined by the presentation \eqref{eq:Gt} has order $2mst$ if and only if the divisibility  conditions {\rm (D1) -- (D5)} from {\rm Proposition \ref{prop:even-necessary}} are satisfied. \hfill $\Box$
\end{proposition}

%%%%%%%%%%%%%%%%%%%%%%%%%%%%%%%%%%%%%
\subsection{Simplifying the divisibility conditions}\label{subsec:even-simplif}
%%%%%%%%%%%%%%%%%%%%%%%%%%%%%%%%%%%%%

The form of the presentation of $G^{(t)}$ given in \eqref{eq:Gt} together with the divisibility conditions {\rm (D1) -- (D5)} from {\rm Proposition \ref{prop:even-necessary}} proved extremely useful in proving Proposition \ref{thm:even-sub-main} by building a chain of group extensions. It turns out, however, that the conditions {\rm (D1) -- (D5)} can be substantially reduced; in what follows we will use the notation and terminology developed in the previous subsections. 
\smallskip

\begin{proposition}\label{prop:even-reduct}
Let $G^{(t)}$ be a group defined by the presentation \eqref{eq:Gt}, with parameters satisfying the divisibility  conditions {\rm (D1) -- (D5)} from {\rm Proposition \ref{prop:even-necessary}}. Then, 
\begin{equation}\label{even-kappa-alpha}
\alpha\equiv -2m/s \pmod t \ \ \ \ {\rm and} \ \ \ \ \kappa\equiv 1 + P_s\beta -2R_s/s\pmod t\ ,
\end{equation}
and the conditions {\rm (D1) -- (D5)} are then equivalent to
\begin{equation}\label{eq:new-cond} 
2(r-1)m/s \equiv \beta m \pmod t \ \ \ 
\ {\rm and} \ \ \ \ \beta(P_s\beta +2-2R_s/s) \equiv 0 \pmod t\ .
\end{equation}
Further, the divisibility conditions {\rm \eqref{eq:new-cond}} may be replaced by a single condition as follows, depending on the parity of $s$. 
\begin{itemize}
\item If $s$ is odd, then the conditions {\rm \eqref{eq:new-cond}} are equivalent to $2(r-1) \equiv \beta m \pmod t$, with $\alpha \equiv -2 \pmod t$ and $\kappa \equiv -1 \pmod t$.
\item If $s$ is even, with letting $\Delta=\gcd\{t,\beta,2m/s\}$ the conditions {\rm \eqref{eq:new-cond}} are equivalent to $\beta s/2\equiv r-1 \pmod{\,t/\Delta}$.
\end{itemize}        
\end{proposition}

\begin{proof}
We first show that $m\mid(r+1)T_m$ and $s\mid2P_s$. To do so, for an integer $q\ge1$ and $N\ge2$, let
\[
 F_N(q)=\sum_{j=0}^{N-1}\sum_{i=0}^{j-1}q^i
       =\sum_{j=0}^{N-2}\binom{N}{j+2}(q-1)^j.
\]
If $p$ is an odd prime dividing $q-1$, then $\nu_p(F_N(q))\ge\nu_p(N)$. If $q$ is odd, then $\nu_2(F_N(q)) \ge\nu_2(N)-1$. Indeed, $\nu_p\binom{N}{j+2}\ge\nu_p(N)-\nu_p(j+2)$; for odd $p$ one has $j\ge\nu_p(j+2)$, and for $p=2$ one has $j\ge\nu_2(j+2)-1$. These inequalities give the claimed bounds term by term. When $q=1$, the same bounds follow directly from $F_N(1)=N(N-1)/2$.
\smallskip

We now apply the obtained bounds to $T_m=F_m(r^2)$. For every odd prime $p\mid m$, the assumption $r^2\equiv 1\pmod{\rad(m)}$ gives $\nu_p(T_m)\ge\nu_p(m)$. If $m$ is even, then $r$ is odd, so $\nu_2(T_m)\ge\nu_2(m)-1$, and the factor $r+1$ supplies the remaining factor of two, proving $m\mid(r+1)T_m$. To proceed, recall that $s\mid2m$ and $m\mid R_s$, whence $s\mid2R_s$. If $p\mid s$ also divides $r-1$, one may apply the above bounds to $P_s=F_s(r)$ to obtain $\nu_p(2P_s)\ge\nu_p(s)$. For any other prime divisor of $s$, one may use the identity $(r-1)2P_s=2R_s-2s$ and cancel the factor $r-1$ mod the corresponding prime power. This established $s\mid2P_s$.
\smallskip

It follows that the quantities $L=(r+1)T_m/m$ and $Q=2P_s/s$ are integers. The obvious identities
$(r^2-1)T_m=S_m-m$ and $(r-1)P_s=R_s-s$ then give $S_m/m=1+(r-1)L$, $mQ=2mP_s/s$ and $(r-1)Q=-2+2R_s/s$. 
\smallskip

Let $E_3=\beta m+(r-1)\alpha$, $E_4 = \alpha R_s/m +P_s\beta + 1 -\kappa$ and $E_5 = \alpha\frac{S_m}{m} +\beta(r+1)T_m+2m/s$ be the expressions appearing, respectively, on the right-hand side of the divisibility conditions (D3) -- (D5) of Proposition \ref{prop:even-necessary}; for a fixed $r$ such that $r^2\equiv 1$ mod ${\rm rad}(m)$ all of $E_3$ -- $E_5$ are assumed to be evaluated as integers {\em before} reduction mod $t$.
Since $E_5-LE_3=\alpha+ 2m/s$, the divisibility conditions imply that $\alpha\equiv -2m/s\pmod t$. Substituting this value of $\alpha$ in $E_4$ yields $\kappa\equiv 1 + P_s\beta -2R_s/s\pmod t$, and by the same token the conditions (D3) and (D2) give the two congruences in \eqref{eq:new-cond}.
\smallskip

Conversely, assume the validity of \eqref{eq:new-cond}, with $\alpha$ and $\kappa$ given by \eqref{even-kappa-alpha}. One then has $E_3\equiv E_4\equiv E_5\equiv 0 \pmod t$, which is equivalent to conditions (D3) -- (D5). The calculation $ 2(\kappa+1)m/s \equiv (2m/s)(2+ P_s\beta-2R_s/s) = Q (m\beta-2(r-1)m/s) \equiv0\pmod t$ implies that $(\kappa+1)\alpha\equiv 0 \pmod t$, giving (D1).
Further, from \eqref{even-kappa-alpha} one has $\kappa+1 \equiv \beta P_s + 2 - 2R_s/s \pmod t$ and by \eqref{eq:new-cond} one sees that $\beta(\kappa+1)\equiv 0 \pmod t$, which is (D2). For completeness, compatibility with the all-permeating congruence $\kappa^2\equiv 1 \pmod t$ is verified by multiplying $E_4$ by $\kappa+1$ and evaluating $\kappa^2-1\equiv \alpha (\kappa+1)R_s/m +\beta(\kappa+1)P_s \equiv0\pmod t$. 
\smallskip

It remains to verify the equivalent forms of \eqref{eq:new-cond}, depending on the parity of $s$. If $s$ is odd, then from the proof of Theorem \ref{thm:simple-even-class} it follows that $s=m$. From $s\mid 2P_s$ one then sees that $P_m/m$ is an integer, and by $(r-1)P_m=R_m-m$ one obtains  $R_s/s= 1+(r-1)P_m/m$, which yields $\beta(P_m\beta+2- 2R_m/m) = \beta (m\beta-2(r-1))P_m/m$. This shows that the second congruence in \eqref{eq:new-cond} follows from the first. Also, the congruences \eqref{even-kappa-alpha} now reduce to $\alpha\equiv-2 \pmod t$ and $\kappa+1\equiv  (m\beta-2(r-1))P_m/m \equiv 0\pmod t$.
\smallskip

Now suppose that $s$ is even, so that $s/2$ divides $m$, and for $k=s/2$ the integer $Q=2P_s/s=P_s/k$ introduced earlier  satisfies $(r-1)Q=-2 + 2R_s/s$. We claim that $\gcd\{2m/s,Q\} =1$. If an odd prime $p$ divides $2m/s$, then $2m/s\mid R_s/k$ and $(r-1)Q=R_s/k-2$ give $(r-1)Q\equiv-2\pmod p$, so $p$ does not divide $Q$. If $2m/s$ is even, then $m$ is even and $r$ is odd. For $e=\nu_2(s)$, in the expansion
\[
 P_s=\sum_{j=0}^{s-2}\binom{s}{j+2}(r-1)^j,
\]
the first term has $2$-adic valuation $e-1$ and for every $j\ge1$ the $j$-th term in the sum is divisible by $2^e$, since
\[
 \nu_2\binom{s}{j+2}+j
 \ge e-\nu_2(j+2)+j\ge e.
\]
It follows that $\nu_2(P_s)=e-1=\nu_2(k)$ and $Q$ is odd, proving the claim (including $r=1$, when only the first term is nonzero).
\smallskip 

Let $F=\beta s/2-r+1$. Using $(r-1)P_s=R_s-s$ and writing the first congruence of \eqref{eq:new-cond} in the form $\beta m - 2(r-1)m/s\equiv 0 \pmod t$, the left-hand sides of this modification of \eqref{eq:new-cond} become, respectively, equal to $2Fm/s$ and $Q\beta F$. By $\gcd\{2m/s,Q\}=1$, their simultaneous divisibility by $t$ is then equivalent to $t\mid\gcd(2m/s,\beta)F$, or, equivalently, to $F\equiv 0 \pmod{t/\Delta}$ for $\Delta  =\gcd\{t,\beta,2m/s\}$. This gives the statement for even $s$ and completes the proof. 
\end{proof}

If the Hamiltonian map to be inflated is a spherical embedding of a cycle on $2m$ vertices, its $t$-inflations admit a short description obtained as an application of Proposition \ref{prop:even-reduct}.

\begin{corollary}\label{cor:even-cycle-infl}
Let $m>1$ and $t\ge1$. The orientably-regular Hamiltonian embeddings of a cycle on $2m$ vertices with edge multiplicity $t$  are in a one-to-one correspondence with the residue classes $\beta$ modulo $t$ satisfying 
$\beta\equiv m-2\pmod{\,t/\Delta\,}$ for $\Delta=\gcd(t,m,\beta)$. These embeddings exist for every $m>1$ and $t\ge1$, and for each such $\beta$ the embedding is unique up to isomorphism; for the remaining parameters one has $s=2$, $r=m-1$, $\alpha\equiv-m \pmod t$ and $\kappa\equiv \beta-m+1\pmod t$ and if $\gcd(m,t)=1$ one has $\beta\equiv m-2\pmod t$ and $\kappa\equiv-1\pmod t$.
\end{corollary}

\begin{proof}
A simple cycle on $2m$ vertices has valency $s=2$, so that one may fix $r=m-1$; the remaining facts in the statement are obvious consequences of Proposition \ref{prop:even-reduct}. The uniqueness follows from the one-to-one correspondence between group presentations and map isomorphism types and we leave out details in this special case. The residue class $\beta\equiv m-2\pmod t$ satisfies the criterion in the statement, which proves existence of $t$-inflations of cycles for every $m>1$ and $t\ge 1$, and if $\gcd(m,t)=1$, then $\Delta=1$, giving then the only residue class $\beta$ mod $t$.
\end{proof}

One may check that the formulae for existence of orientably-regular but not necessarily Hamiltonian $t$-inflations of simple cycles embedded on a sphere, given in \cite[Theorem~2.2 and Corollary~2.4]{H+} and adapted to Hamiltonian embeddings, match the congruence conditions imposed by our Corollary \ref{cor:even-cycle-infl}.

%%%%%%%%%%%%%%%%%%%%%%%%%%%%%%%%%%%%%%%%%%
\subsection{Classification in terms of order and multiplicity}\label{subsec:even-classif}
%%%%%%%%%%%%%%%%%%%%%%%%%%%%%%%%%%%%%%%%%%

We are now ready to state and prove a classification result for Hamiltonian orientably-regular maps on an even number of vertices, which refers to congruences contained in Proposition \ref{prop:even-reduct} only implicitly, in terms of a condition equivalent to their solvability.

\begin{theorem}\label{thm:even-inflation-existence}
Let $n=2m$ be an even integer for $m\ge 2$, and let $r$ be a positive integer such that $r^2\equiv 1 \pmod{{\rm rad}(m)}$. A simple orientably-regular Hamiltonian map $M$ determined by $r$ on $n$ vertices and of valency $s$ admits a Hamiltonian $t$-inflation $M^{(t)}$ if and only if $\gcd\{m,t\}\mid r^2-1$. In particular, $M$ admits a Hamiltonian $t$-inflation for {\rm every} $t\ge1$ if and only if $r^2\equiv1\pmod m$, or, equivalently, if and only if $M$ is reflexible.
\end{theorem}

\begin{proof}
We need to prove that the congruences \eqref{even-kappa-alpha} and \eqref{eq:new-cond} from Proposition \ref{prop:even-reduct} have a solution $\beta$ mod $t$ if and only if $\gcd\{m,t\}\mid r^2-1$. Letting $h=2m/s$ and $d=\gcd(m,t)$ we first show that these congruences have a solution if and only if $d\mid h(r-1)$. This condition is clearly necessary, since it is the solvability condition for the first (linear) congruence in \eqref{eq:new-cond}.

Regarding sufficiency, for odd $s$ by Proposition \ref{prop:even-reduct} the linear congruence is sufficient by itself, and we focus on even $s$, letting $s=2\sigma$. Then $m=h\sigma$, and, for $F=\beta\sigma-r+1$, the criterion of \ref{prop:even-reduct} is equivalent to the pair of conditions $t\mid hF$, and $t\mid\beta F$.
Assume that $d\mid h(r-1)$ and let $p^e\parallel t$. If $\nu_p(\sigma)\le\nu_p(r-1)$, the congruence $\beta\sigma \equiv r-1\pmod{p^e}$ is solvable, and any such solution makes both $hF$ and $\beta F$ divisible by $p^e$. Here $\nu_p(0)=\infty$, so this also covers the case when $r=1$. The other case to consider is when  $\nu_p(r-1) <\nu_p(\sigma)$. Then, since $\nu_p(m)=\nu_p(h)+\nu_p(\sigma)>\nu_p(h)+ \nu_p(r-1)$, the condition $d\mid h(r-1)$ forces $e\le\nu_p(h)+ \nu_p(r-1)$. Taking $\beta\equiv 0\pmod{p^e}$ then makes both $hF$ and $\beta F$ divisible by $p^e$. By CRT these choices of $\beta$ combine in a common solution mod $t$ of the congruences \eqref{even-kappa-alpha} and \eqref{eq:new-cond}, proving sufficiency of the condition $\gcd(m,t)\mid r^2-1$. 
\smallskip

We proceed with eliminating $s$ from the statement. When $s$ is even, the prime-power valency formulae in the proof of Theorem \ref{thm:simple-even-class} give $h=2m/s=\gcd\{m,r+1\}$. Since $d\mid m$, one has $\gcd\{d,h\}= \gcd\{d,r+1\}$, so that the condition $d\mid h(r-1)$ is equivalent to $d/\gcd\{d,r{+}1\}\mid r-1$, which in turn is equivalent to $d\mid r^2-1$. For odd $s$, one necessarily has $s=m$, and $r\equiv 1 \pmod{\rad(m)}$, with $h=2$ and $\gcd(m,r+1)=1$, so that $d\mid h(r-1)$ and $d\mid r^2-1$ are both equivalent to $d\mid r-1$.

It remains to address the last part of the statement. If a $t$-inflation $M^{(t)}$ of $M$ exists for {every} $t\ge 1$, then taking $t=m$ gives $m\mid r^2-1$. Conversely, this divisibility condition implies existence of $M^{(t)}$ for every $t\ge 1$. Interpreting this observation in terms of reflexibility of $M$ follows from \cite[Theorem 3.7]{CT}. 
\end{proof}

For example, it follows from Theorem \ref{thm:even-inflation-existence} that every simple orientably-regular Hamiltonian map $M$ on $2m$ vertices admits a $t$-inflation for every positive $t\equiv 1 \pmod m$. This means that for a fixed map with an even number of vertices, the set of admissible edge multiplicities may be unbounded, which is in sharp contrast to bounded edge multiplicities for maps with an odd number of vertices, by Theorem \ref{thm:odd-inflation-classification}.

%%%%%%%%%%%%%%%%%%%%%%%%%%%%%%%
\subsection{Isomorphism and enumeration}\label{subsec:even-iso-enum}
%%%%%%%%%%%%%%%%%%%%%%%%%%%%%%%

By the general theory of orientably-regular maps, summed up in the first two sections, for $m\ge 2$ the isomorphism types of simple Hamiltonian orientably-regular maps $M=\Map(G;x,y)$ of type $\{2m,s\}$ are in a one-to-one correspondence with isomorphism types of presentations \eqref{eq:pres-even} of the groups $G=\Aut^+(M)$ in terms of the generating pair $(x,y)$. For every $t\ge 1$ this extends to Hamiltonian orientably-regular $t$-inflations $M^{(t)}=\Map(G^{(t)};u,v)$ of type $\{2m,ts\}$ and presentations \eqref{eq:Gt} of the groups $G^{(t)}=\Aut^+(M^{(t)})$ in terms of the generating pair $(u,v)$, with a branched covering $M^{(t)}\to M$ with branching index $t$ at every vertex, induced by the projection $G^{(t)}\to G$ given by $(u,v)\mapsto (x,y)$. By Proposition \ref{prop:even-reduct} the presentation \eqref{eq:Gt} of $G^{(t)}$   depends, besides the obvious parameters $t$, $m$, $r$ such that $r^2\equiv 1$ mod ${\rad}(m)$, $1\le r\le m$, and $s$ being the smallest $i$ such that $m\mid R_i$, only on a single additional value of $\beta$ mod $t$ given by \eqref{eq:new-cond}; the remaining parameters $\kappa$ and $\alpha$ are then determined by \eqref{even-kappa-alpha}, or by their itemized version in the last part of Proposition \ref{prop:even-reduct} depending on parity of $s$. We will refer to such a triple $(m,r,s)$ as satisfying {\em the standard requirements}. With this terminology we offer the following isomorphism and uniqueness statement.

\begin{theorem}\label{thm:even-classification}
Let $S$ be the set of triples $(m,r,s)$ satisfying the standard requirements, let $t\ge 1$, and let $\beta$ be determined by the condition \eqref{eq:new-cond} of {\rm Proposition \ref{prop:even-reduct}}. Then, isomorphism types of presentations \eqref{eq:Gt} of groups of order $2mst$ for $\beta$ given by \eqref{eq:new-cond} and parameters $\alpha,\,\kappa$ derived from \eqref{even-kappa-alpha}, are in a one-to-one correspondence with isomorphism types of orientably-regular Hamiltonian maps on $2m$ vertices, of valency $st$  and with edge multiplicity $t$.
\end{theorem}

\begin{proof}
The statement follows from the material accumulated in the previous five subsections, and we only give a sketch. Suppose that two Hamiltonian orientably-regular maps on $2m$ vertices are isomorphic; this automatically implies the same edge multiplicity $t$ in both, and hence the same valency $s$ in their simple quotients. By \cite[Theorem 3.2]{CT}, isomorphism types of simple quotients are in a one-to-one correspondence with isomorphism types of presentations of the form \eqref{eq:pres-even}. The way the lifted presentation \eqref{eq:Gt} is derived from \eqref{eq:pres-even} implies that the value of the parameter $\beta$ mod $t$ (and hence the values of all the remaining parameters) depend only in isomorphism type of the presentation \eqref{eq:Gt}. It follows that isomorphic $t$-inflations give isomorphic derived presentations of their automorphism groups. The converse is obvious.
\end{proof}

To enumerate the possibilities referred to in Theorem \ref{thm:even-classification} for a triple $(m,r,s)$ satisfying the standard requirements we introduce extra notation. For even $s$ and a prime prime divisor $p$ of $t$ with $p^e \parallel t$ we let $A=\nu_p(s/2)$, $B=\nu_p(2m/s)$ and $C=\nu_p(r-1)$ with $\nu_p(0)=\infty$. Further, using $D=C-A$ (with $D=\infty$ if $r=1$) and $E=e-A$, for $p\mid t$ we define $N_p$ by \begin{equation}\label{eq:even-local-number}
 N_p=
 \begin{cases}
 p^{\min\{e,C\}},&C<A,\\
 p^e,&C\ge A,\ e\le A,\\
 p^{A+\min\{B,\lfloor E/2\rfloor\}},
    &C\ge A,\ e>A,\ E\le2D,\\
 p^{A+\min\{B,D\}}+\varepsilon p^{A+D},
    &C\ge A,\ e>A,\ E>2D,
 \end{cases}
\end{equation}
where $\varepsilon$ is equal to $1$ or $0$, depending on whether $E\le B+D$ or $E>B+D$.  

\begin{theorem}\label{thm:even-infl-count}
For a triple $(m,r,s)$ satisfying the standard requirements and for $t\ge 1$ let $N(m,r,s,t)$ be the number of the corresponding orientably-regular Hamiltonian maps on $2m$ vertices with valency $st$ and edge multiplicity $t$, up to isomorphism. Then, $N(m,r,s,t)=0$ if $\gcd(m,t)\nmid r^2-1$, and $N(m,r,s,t)=\gcd(m,t)$ if $\gcd(m,t) \mid r^2-1$ and $s$ is odd. In all the remaining cases when $s$ is even and $\gcd(m,t) \mid r^2-1$ one has  $N(m,r,s,t)= \prod_{p^e\parallel t}N_p$, with the value equal to $1$ if $t=1$. In particular, if $s$ is even, $\gcd(m,t)\mid r^2-1$ and $\gcd(2m/s,t)=1$, then $N(m,r,s,t)=\gcd(m,t)$ in all cases, so that that $N(m,r,s,t)=1$ if $\gcd(m,t)=1$.
\end{theorem}

\begin{proof}
By Theorem~\ref{thm:even-classification}, it suffices to enumerate the residue classes $\beta$ mod $t$ satisfying the congruences \eqref{eq:new-cond} from Proposition \ref{prop:even-reduct} and focus on the case when $\gcd(m,t) \mid r^2-1$, by Theorem~\ref{thm:even-inflation-existence}. Then, for odd $s$, Proposition \ref{prop:even-reduct} reduces the conditions to the linear congruence $m\beta\equiv 2(r-1)\pmod t$, which has exactly $\gcd(m,t)$
solutions.
\smallskip

In all what follows let $s$ be even and let $\gcd(m,t) \mid r^2-1$. As we saw in the proof of Proposition \ref{prop:even-reduct},  letting $F=1-r+\beta s/2$ the congruences \eqref{eq:new-cond} are equivalent to $t\mid 2mF/s$ and $t\mid\beta F$. Applying CRT one obtains $N(m,r,s,t)= \prod_{p^e\parallel t}U_p$, where $U_p$ is the number of the residue classes of $\beta$ mod $p^e$ for divisors $p$ of $t$ such that $p^e\mid 2mF/s$ and $p^e\mid\beta F$. This pair of divisibility conditions will be referred to as ${\rm div}(F)$ in the remaining part of the proof, in which we aim to show that $U_p=N_p$.
\smallskip

If $C<A$, then $\nu_p(F)=C$ for every $\beta$. The assumption that $\gcd(m,t) \mid r^2-1$ ensures that $e\le B+C$, and the conditions ${\rm div}(F)$ then reduce to $p^{\max\{0,e-C\}}\mid\beta$, giving $p^{\min\{e,C\}}$ solutions.
\smallskip

Suppose next that $C\ge A$. If $e\le A$, each of the conditions in ${\rm div}(F)$ hold for every residue, giving a total of $p^e$ solutions. If $e>A$, for the rest of the proof let $k=s/2 = p^Ak_0$, where $p\nmid k_0$, and let $E=e-A$, $\rho =(r-1)/p^A$ and $\lambda =k_0\beta$. After dividing by $p^A$ the conditions in ${\rm div}(F)$ become $2m(\lambda -\rho)/s\equiv 0 \pmod{p^E}$ and $\lambda(\lambda -\rho)\equiv 0 \pmod{p^E}$, with $\nu_p(\rho)=D$. Each solution $\lambda$ mod $p^E$ then gives exactly $p^A$ residue classes $\beta$ modulo $p^e$.
\smallskip

If $E\le2D$, the quadratic condition of ${\rm div}(F)$ is equivalent to $p^{\lceil E/2\rceil}\mid \lambda$. Combining this with the linear condition of ${\rm div}(F)$ gives $\lambda \equiv \rho \pmod{p^{\max\{\lceil E/2\rceil,E-B\}}}$, and there are $p^{\min\{B,\lfloor E/2\rfloor\}}$ such residue classes mod $p^E$.
\smallskip

If $E>2D$, solution of the quadratic condition of ${\rm div}(F)$ splits into two disjoint branches. The branch with $\nu_p(\lambda)=D$ satisfies both conditions in ${\rm div}(F)$  precisely when $\lambda \equiv \rho \pmod{p^{E-\min\{B,D\}}}$, giving $p^{\min\{B,D\}}$ such residue classes. The other branch, with $\lambda\equiv0\pmod{p^{E-D}}$, has  $\nu_p(\lambda -\rho)= D$, so that the linear condition of ${\rm div}(F)$ holds if and only if $E\le B+D$, in which case its contribution represents $p^D$ residue classes. 
\smallskip

Multiplication by the number $p^A$ of possible lifts then proves that $U_p=N_p$ in all cases, where $N_p$ is given by \eqref{eq:even-local-number}.
\smallskip 

If $\gcd(2m/s,t)=1$, the conditions in ${\rm div}(F)$ reduce to $s/2\beta\equiv r-1\pmod t$. When solvable, this congruence has $\gcd(s/2,t)=\gcd(m,t)$ solutions, since $m=(s/2)(2m/s)$. The assertion for $\gcd(m,t)=1$ follows immediately, the case for $s$ odd having been already established.
\end{proof}

%%%%%%%%%%%%%%%%%%%%%%%%%%%%%%%%%%%%%%%%%%%%%%%%%%%%%%%%%%%%%%%%%%%%%%%%%%%%%%

\section{Concluding remarks: automorphism groups and chirality}\label{sec:conclusions}

%%%%%%%%%%%%%%%%%%%%%%%%%%%%%%%%%%%%%%%%%%%%%%%%%%%%%%%%%%%%%%%%%%%%%%%%%%%%%%

The material of Sections \ref{sec:odd} \ref{sec:even} offers a wealth of additional information about simple orientably-regular Hamiltonian maps. For instance, from Corollaries \ref{cor:odd-enum-simp} and \ref{cor:even-enum-simp} it follows that if the number of vertices is free to choose, then for every given valency $s\ge 2$ there is a simple Hamiltonian orientably-regular map of valency $s$; it is sufficient to take $n=2s$ and $r=1$. By the same token one has the following consequence. 

\begin{corollary}\label{cor:simple-unique}
There is exactly one simple orientably-regular Hamiltonian map on $n\ge3$ vertices if and only if either $n$ is odd and square-free, or $n=4$. \hfill $\Box$
\end{corollary}

The last assertion allows for an interesting continuation if multiple edges are allowed. Keeping $4=n=2m$ and $r=1$, for an arbitrary $t\ge 1$ take $\beta=0$. Then $s=2$, the condition \eqref{eq:new-cond} from Proposition \ref{prop:even-reduct} is satisfied and the relations \eqref{even-kappa-alpha} give $\kappa\equiv-1 \pmod t$ and  $\alpha\equiv-2\pmod t$. The resulting Hamiltonian orientably-regular map has four vertices and is of type $\{4,2t\}$. Its underlying graph is the cycle of length four with each edge replaced by $t$ parallel edges. But the interesting feature here is at a group-theoretic level -- namely, if $t>2$, the kernel of the action of its automorphism group on vertices is not central. Thus, the restriction $st\mid4m$ for central kernels (when $\kappa \equiv1\pmod t$) in Corollary~\ref{cor:even-general-central-bound} cannot be removed if arbitrary Hamiltonian inflations are considered.
\smallskip

The last remark calls for revisiting the structure of automorphism groups of orientably-regular Hamiltonian maps, which we will do next. We will then also discuss reflexibility of such maps and illustrate our results on a few examples.

%%%%%%%%%%%%%%%%%%%%%%%%%%%%%%%%%%%%%%%%%%%%
\subsection{Cayley structure of automorphism groups of Hamiltonian maps}
%%%%%%%%%%%%%%%%%%%%%%%%%%%%%%%%%%%%%%%%%%%%

For odd $n$, by Proposition~\ref{prop:e1f0} for the commutator subgroup of the automorphism group $G^{(t)}=\langle u,v\rangle$ of a $t$-inflation of an orientably-regular Hamiltonian map on $n$ vertices with edge multiplicity $t$, given by the presentation \eqref{eq:G(n,r;t)}, one has
\begin{equation}\label{eq:odd-structure-summary}
 (G^{(t)})'=\langle (uv^{s/2})^2v^{-s}\rangle\cong C_n \ \ \ {\rm and} \ \ \ 
 \qquad G^{(t)}=(G^{(t)})'\rtimes\langle v\rangle\cong C_n\rtimes C_{st}\ .
\end{equation}
The subgroup $(G^{(t)})'$ intersects the vertex stabilizer trivially and has order equal to the number of vertices, hence acts regularly on the vertices. In particular, the inflated maps retain a normal vertex-regular cyclic subgroup, which makes them {\em balanced Cayley maps} by the terminology introduced in \cite{SkSi}. The conjugation by $v$ acts on this subgroup by raising its generator in the power of $r$, and its kernel in $\langle v\rangle$ is exactly $\langle v^s\rangle$. 
\smallskip

The situation For even $n$ is strikingly different, and with $G{(t)}$ defined by the presentation \eqref{eq:Gt}  the arguments in the proof of Proposition \ref{prop:even-necessary} yield a chain of normal subgroups
$\langle v_{\sast}\rangle\le\langle w,v_{\sast}\rangle\le \langle u,w,v_{\sast}\rangle\le G^{(t)}$
of orders $t$, $mt$, $2mt$ and $2mst$, respectively. The first term may fail to be central, while the quotient $G^{(t)}/\langle v_\sast \rangle$ is isomorphic to $D_m\rtimes C_s$. But the commutator subgroup $(G{(t)})'$ can still be described directly using the parameters given by Proposition \ref{prop:even-reduct}. 

\begin{proposition}\label{prop:even-derived}
For every $t\ge 1$ and a triple $(m,r,s)$ satisfying the standard requirements, with $\beta$ fulfilling the conditions \eqref{eq:new-cond} and with $\kappa$ and $\alpha$ given by \eqref{even-kappa-alpha}, let $\Delta =\gcd\{t,\beta,2m/s\} =\gcd(t,\alpha,\beta,\kappa-1)$. Then, 
\[
 (G^{(t)})'=\langle w,v_{\sast}^\beta,v_{\sast}^{\kappa-1}\rangle,\ \ \ \ 
 (G^{(t)})'\cap\langle v_{\sast}\rangle=\langle v_{\sast}^\Delta\rangle, \ \ \ {\rm and}\ \ \   G^{(t)}/(G^{(t)})'\cong C_2\times C_{s\Delta}, 
\]
with $s\Delta\mid2m$ and $|(G^{(t)})'|= mt/\Delta$. 
\end{proposition}

\begin{proof}
One has $w\in (G^{(t)})'$ for $w=[u,v]$, and the conjugation relations of \eqref{eq:Gt} for $w$ and $v_{\sast}$ then give $v_{\sast}^\beta,v_{\sast}^{\kappa-1}\in (G^{(t)})'$. The subgroup generated by these elements is normal, and forming a corresponding quotient of $(G^{(t)})$ makes the images of the generators $u,v$ commute, implying that $\langle w,v_{\sast}^\beta,v_{\sast}^{\kappa-1}\rangle = (G^{(t)})'$.
\smallskip

Using $w^m=v_{\sast}^\alpha$, one sees that the intersection $(G^{(t)})_{\sast}$ of $(G^{(t)})'$ with $\langle v_{\sast}\rangle$ is generated by $v_{\sast}^\alpha,v_{\sast}^\beta,v_{\sast}^{\kappa-1}$. We show that this intersection is precisely $\langle v_{\sast}^\Delta\rangle$. Indeed, using $\alpha\equiv-2m/s \pmod t$ and $\kappa-1\equiv -(2m/s) (R_s/m)+ P_s\beta\pmod t$ from \eqref{even-kappa-alpha}, the two ways of expressing $\Delta$ agree. The image of $(G^{(t)})'$ in the quotient $G$ given by \eqref{eq:pres-even} is generated by the commutator $[x,y]$, of order $m$, which then implies that $|(G^{(t)})'|=mt/\Delta$.
\smallskip

It remains to identify the abelianisation. The way $\Delta$ has been introduced gives $\Delta\mid2m/s$. The assignment $u\mapsto(1,0)$, $v\mapsto(0,1)$ then respects the presentation in $C_2\times C_{s\Delta}$: the relations involving $w$ become trivial, and the face relation is satisfied because $s\Delta\mid2m$. This gives an epimorphism from $G^{(t)}/(G^{(t)})'$ onto $C_2\times C_{s\Delta}$, and as both groups have order $2s\Delta$, the epimorphism is an isomorphism.
\end{proof}

Independently of the parity of $n$ one sees that the cyclic group $\langle uv\rangle$ acts regularly on vertices of the inflated map $M^{(t)}$, and this is valid even when the action of $G^{(t)}$ on vertices has a nontrivial kernel. Thus, the orientably-regular Hamiltonian maps are Cayley maps in the simple case and Cayley `multi-maps' in the presence of parallel edges, in both cases for $C_n$. In the odd case the normal cyclic subgroup in \eqref{eq:odd-structure-summary} renders an additional balanced representation, but the cyclic group induced by face rotation and the commutator subgroup need not coincide.

%%%%%%%%%%%%%%%%%%%%%%%%%%
\subsection{Chirality}
%%%%%%%%%%%%%%%%%%%%%%%%%%

With our convention for a distinguished pair $(u,v)$ of generators of the automorphism group $G^{(t)}$ of a Hamiltonian orientably-regular maps $M^{(t)} = \Map(G^{(t)};u,v)$, the mirror image $M^{(t)}_{\rm mir}$ of $M^{(t)}$ is defined as $\Map(G^{(t)};u,v^{-1})$, that is, by replacing the generating automorphism representing rotation about a fixed vertex by $v^{-1}$, representing `the same' rotation but in the opposite direction. Equivalently, in the presentation of $G^{(t)}$ given in \eqref{eq:Gt}, for the group of the mirror image one replaces $v$ by $v^{-1}$ in every relator. This way one has the same abstract group but the presentations might or might not represent isomorphic maps, and $M^{(t)}$ is then isomorphic to $M^{(t)}_{\rm mir}$ if and only if the group $G^{(t)}= \langle u,v\rangle$ with presentation \eqref{eq:Gt} admits an automorphism fixing $u$ and inverting $v$. Since the square of such an automorphisms is the identity, the full automorphism group of a reflexible orientably-regular map $M^{(t)}$ with $G^{(t)}=\Aut^+(M^{(t)})$ is isomorphic to $G^{(t)}\rtimes C_2$, where the action of the second factor is induced by the automorphism of $G^{(t)}$ given by $(u,v)\mapsto (u,v^{-1})$. For a statement of a corresponding result, recall that .

\begin{proposition}\label{prop:odd-mirrors}
For odd $n>1$, a Hamiltonian orientably-regular map on $n$ vertices for $r\equiv -1 \pmod {\rad(n)}$ and with unspecified edge multiplicity is reflexible if and only if $r\equiv-1\pmod n$, and the number of such maps is equal to $\tau(n)$, the number of divisors of $n$. 
\end{proposition}

\begin{proof}
If $M^{(t)}$ is an orientably-regular Hamiltonian map with unspecified edge multiplicity on an odd number $n>1$ vertices, we saw that the commutator subgroup of $\Aut^+(M^{(t)})=\langle u,v\rangle$ is cyclic, of order $n$, and conjugation by $v$ acts on its generator by raising it in the power of $r$. If the group admits an automorphism such that $(u,v)\mapsto (u,v^{-1})$, in the corresponding action $r$ is replaced with $r^{-1}$. Since the map and its mirror image have the same edge-multiplicity, uniqueness of the odd-order inflation identifies the mirror as stated. Reflexibility is therefore equivalent to $r^2\equiv1\pmod n$. But for an odd prime power dividing $n$, the only square root of $1$ congruent to $-1$ mod that prime is $-1$ itself. Since $r\equiv-1\pmod{\rad(n)}$, this gives $r\equiv-1\pmod n$. The converse is obvious. But for such an $r$ one has $s=2$, and the feasible  multiplicities are precisely those dividing $n$ giving exactly $\tau(n)$ such reflexible Hamiltonian maps on $n$ vertices.
\end{proof}

For even order, reflection changes not only the residue $r$ but may also change the remaining parameters of the inflation; moreover, one has to be cautious because a reflexible simple Hamiltonian orientably-regular map may admit inflations that are not reflexible. 

\begin{proposition}\label{rem:even-mirror}
Let $(m,r,s)$ satisfy the standard requirements, and let $r^*$ be fixed representative of $r^{-1}$ mod $m$, $1\le r^* \le m-1$. Let $M^{(t)}$ be an orientably-regular Hamiltonian map on $2m$ vertices and edge multiplicity $t\ge 1$, determined by the remaining parameters $(\beta,\alpha,\kappa)$ from \eqref{eq:new-cond} and \eqref{even-kappa-alpha} of {\rm Proposition \ref{prop:even-reduct}}. Then, the triple satisfying the standard requirements and associated with the mirror image $M^{(t)}_{\rm mir}$ is $(m,r^*,s)$, and the remaining parameters $(\beta',\alpha',\kappa')$ for $M^{(t)}_{\rm mir}$ fulfilling \eqref{eq:new-cond} and \eqref{even-kappa-alpha} are given by $\beta'= -r^*\beta + 2(r^*r-1)/s \pmod t$ and $\alpha'= \alpha$, $\kappa'= \kappa$. The map $M^{(t)}$ is reflexible if and only if \begin{equation}\label{eq:even-reflexibility}
 r^2\equiv1\pmod m \ \ \ \ {\rm and} \ \ \ \ (r+1)\beta-2(r^2-1)/s \equiv 0\pmod t\ .
\end{equation}
\end{proposition}

\begin{proof}
For the generating pair $(u',v')$ of $\Aut(M^{(t)}_{\rm mir})$, that is, for $u'=u$ and $v'=v^{-1}$, the corresponding elements from the presentation \eqref{eq:Gt} are $v_{\sast}'=v_{\sast}^{-1}$ and $w'=uv^{-1}uv =v^{-1}w^{-1}v$. Let $\alpha$ and $\kappa$ be the values recovered from $m,\,r,\,t,\,\beta)$ by \eqref{even-kappa-alpha}. If $\eta = \beta r^*+\alpha (r^*r-1)/m$, one may check that $v^{-1}wv= w^{r^*}v_{\sast}^{-\eta }$ and $w'=w^{-r^*}v_{\sast}^\eta $. It follows that $(w')^m=(v_{\sast}')^\alpha$ and $uv_{\sast}'u^{-1}=(v_{\sast}')^\kappa$. Conjugating $w'$ by $v^{-1}$ gives $v^{-1}w'v =w^{-(r^*)^2}v_{\sast}^{\eta r^*+\eta} =(w')^{r^*}(v_{\sast}')^{-\eta }$, which yields the expected value $\beta'=-\eta $.
\smallskip

Since $\alpha\equiv-2m/s$, it follows that $\beta'\equiv -\beta r^* + 2(r^*r-1)/s \pmod t$. The simple quotient map of $M^{(t)}_{\rm mir}$ has the same valency $s$, and one may check that the parameters $\alpha$ and $\kappa$ remain unchanged. By the uniqueness in Theorem~\ref{thm:even-classification}, the map is reflexible precisely
when $r^*=r$ and $-r\beta+2(r^2-1)/s\equiv\beta \pmod t$, which are the two conditions in \eqref{eq:even-reflexibility}.
\end{proof}

For simple cyclic Cayley maps, the reflexibility criteria are those of Conder and Tucker~\cite{CT}. Combining them with the standard count of square roots of $1$ mod prime powers and CRT gives the following enumeration.

\begin{corollary}\label{cor:simple-reflexibility}
For odd $n>1$, the only reflexible simple Hamiltonian map is the equatorial map of valency $2$. For even $n=2m>2$, a simple Hamiltonian map is reflexible if and only if $r^2\equiv1\pmod m$. If $m=2^e\prod_{i=1}^w p_i^{e_i}$ with the $p_i$ odd, the number of reflexible simple maps is $R(e)2^w$, where
\[
 R(e)=\begin{cases}
 1,&e=0,1,\\
 2,&e=2,\\
 4,&e\ge3.
 \end{cases}
\]
\end{corollary}

As an illustration of the additional condition in~\eqref{eq:even-reflexibility}, take the map $M_0=M^{(t)}$ associated with the quadruple $(m,r,t,\beta) =(3,1,3,1)$, with $s=3$, and of type $\{6,9\}$. The two congruences of \eqref{eq:new-cond} hold, and the conditions \eqref{even-kappa-alpha} give $\kappa\equiv2 \pmod3$ and $\alpha\equiv 1\pmod3$. The second reflexibility condition gives $2\not\equiv0\pmod3$, so that $M_0$ is a chiral map (of genus $7$, as it follows from Euler's formula), whereas its simple quotient, of type $\{6,3\}$, is reflexible. Even among simple maps, the `Hamiltonian congruence' $r^2\equiv 1 \pmod {\rm rad}(m)$ and the first reflexibility congruence in \eqref{eq:even-reflexibility} must be distinguished. For example, with $n=18$ and $r=2$ mod $9$ one has $r^2\equiv1\pmod3$ but not mod $9$; the resulting orientably-regular map of type $\{18,6\}$ is Hamiltonian but chiral (and of genus $16$).

%%%%%%%%%%%%%%%%%%%%%%%%%%%%%%%%%%%
\subsection{Presentations and particular cases}
%%%%%%%%%%%%%%%%%%%%%%%%%%%%%%%%%%%

The isomorphism question is sensitive to the choice of distinguished generators. In the even case, the change $w\mapsto wv_{\sast}^{j}$ leaves the map unchanged but changes its presentation parameters in \eqref{eq:Gt}. Every such orbit of parameter choices has $t$ elements and contains exactly one choice with $\beta=\delta=0$. The canonical form is therefore needed when the presentations are used for enumeration. After this normalization, $\beta$ is the only parameter still to be selected for fixed $m,r,t$, and its two congruences determine all the maps with these data. The only additional identification, if orientation is not prescribed, is the mirror transformation above.

In the odd case, the groups for $n=9$, $r=2$ and $r=5$ give a useful comparison. They are isomorphic as abstract split extensions $C_9\rtimes C_6$, since one can invert a complement generator. Their distinguished generators, however, determine non-isomorphic oriented maps, exchanged by reflection. There are two allowed multiplicities, $t=1,3$, for each of these residues. The remaining simple residue $r=8$ has valency $2$ and allows $t=1,3,9$. Thus there are seven maps on nine vertices with arbitrary edge-multiplicity, of which three are reflexible, in agreement with~\eqref{eq:odd-total}.

For comparison with the even-order congruences, Table~\ref{tab:small-even} lists the simple maps for the first few even values of $n$. 
\begin{table}[H]
\centering\small
\begin{tabular}{@{}r l r l@{}}
\toprule
$n$ & $(r,s)$ & $n$ & $(r,s)$\\
\midrule
4 & $(1,2)$ & 6 & $(1,3),(2,2)$\\
8 & $(1,4),(3,2)$ & 10 & $(1,5),(4,2)$\\
12 & $(1,6),(5,2)$ & 14 & $(1,7),(6,2)$\\
16 & $(1,8),(3,4),(5,8),(7,2)$ & 18 & $(1,9),(2,6),(4,9),$\\
   & & & $(5,6),(7,9),(8,2)$\\
20 & $(1,10),(9,2)$ & 22 & $(1,11),(10,2)$\\
24 & $(1,12),(5,4),(7,6),(11,2)$ & 26 & $(1,13),(12,2)$\\
28 & $(1,14),(13,2)$ & 30 & $(1,15),(4,6),(11,10),(14,2)$\\
\bottomrule
\end{tabular}
\caption{Parameters and valencies of simple Hamiltonian maps of small even order.}\label{tab:small-even}
\end{table}

\begin{figure}[H]
\begin{center}
\begin{tikzpicture}[scale=1.5]

\pgfmathsetmacro{\n}{6}
\pgfmathsetmacro{\radius}{1}
\foreach \i in {1,...,\n} {
\coordinate (p\i) at ({360/\n * (\i - 1)}:\radius);
}

\pgfmathsetmacro{\n}{6}
\pgfmathsetmacro{\radius}{1.72}
\pgfmathsetmacro{\rotate}{60}
\foreach \i in {1,...,\n} {
\coordinate (s\i) at ({360/\n * (\i - 1) + \rotate}:\radius);
}
\foreach \i in {1,...,\n} {\fill (s\i) ;}

\pgfmathsetmacro{\n}{6}
\pgfmathsetmacro{\radius}{2}
\pgfmathsetmacro{\rotate}{30}
\foreach \j in {1,...,\n} {
\coordinate (m\j) at ({360/\n * (\j - 1) + \rotate}:\radius);
}
\foreach \j in {1,...,\n} {\fill (m\j) ;}

\fill[yellow!20] (p1)--(p2)--(p3)--(p4)--(p5)--(p6)--(p1);
\fill[green!20] (p1)--(p6)--(s5)--(m6)--(s6)--(p1);
\fill[green!20] (p2)--(p3)--(s2)--(m2)--(s1)--(p2);
\fill[green!20] (p4)--(p5)--(s4)--(m4)--(s3)--(p4);
\fill[purple!20] (p1)--(p2)--(s1)--(m1)--(s6)--(p1);
\fill[purple!20] (p3)--(p4)--(s3)--(m3)--(s2)--(p3);
\fill[purple!20] (p5)--(p6)--(s5)--(m5)--(s4)--(p5);

\foreach \i in {6,...,2} {\draw[thin] (p\i) -- (p\the\numexpr\i-1\relax);}
\draw[thin] (p1) -- (p6);
\draw[thin] (s6)--(p1);
\draw[thin] (s1)--(p2);
\draw[thin] (s2)--(p3);
\draw[thin] (s3)--(p4);
\draw[thin] (s4)--(p5);
\draw[thin] (s5)--(p6);

\pgfmathsetmacro{\n}{6}
\pgfmathsetmacro{\radius}{2}
\pgfmathsetmacro{\rotate}{30}
\foreach \i in {1,...,\n} {
\coordinate (t\i) at ({360/\n * (\i - 1) + \rotate}:\radius);
}

\foreach \i in {6,...,2} {\draw[dashed] (t\i) -- (t\the\numexpr\i-1\relax);}
\draw[dashed] (t1) -- (t6);

\draw[dashed, thin,
   decoration={markings,
     mark=at position 0.6 with {\arrow{stealth}},
   },
   postaction={decorate}
 ] (m3)--(m2);

\draw[dashed, thin,
   decoration={markings,
     mark=at position 0.6 with {\arrow{stealth}},
     mark=at position 0.7 with {\arrow{stealth}}
   },
   postaction={decorate}
 ] (m2)--(m1);

 \draw[dashed, thin,
   decoration={markings,
     mark=at position 0.6 with {\arrow{stealth}},
     mark=at position 0.7 with {\arrow{stealth}},
     mark=at position 0.8 with {\arrow{stealth}}
   },
   postaction={decorate}
 ] (m1)--(m6);

 \draw[dashed, thin,
   decoration={markings,
     mark=at position 0.6 with {\arrow{stealth}},
     mark=at position 0.7 with {\arrow{stealth}},
     mark=at position 0.8 with {\arrow{stealth}}
   },
   postaction={decorate}
 ] (m3)--(m4);

\draw[dashed, thin,
   decoration={markings,
     mark=at position 0.6 with {\arrow{stealth}},
     mark=at position 0.7 with {\arrow{stealth}}
   },
   postaction={decorate}
 ] (m4)--(m5);

\draw[dashed, thin,
   decoration={markings,
     mark=at position 0.6 with {\arrow{stealth}},
   },
   postaction={decorate}
 ] (m5)--(m6);

\foreach \i in {1,...,6} {\fill (p\i) circle (1pt);}
\end{tikzpicture}
\caption{The orientably-regular Hamiltonian embedding of $K_{3,3}$ on the torus; the shaded regions represent its three Hamiltonian faces.}
\label{fig:hm}
\end{center}
\end{figure}
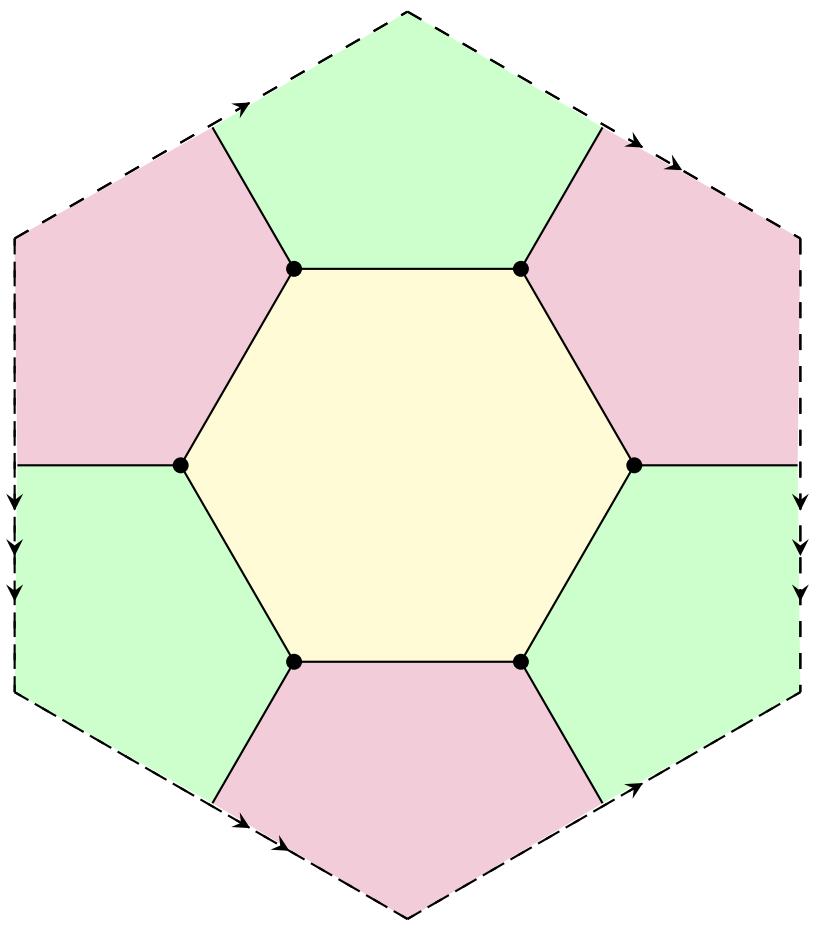

The types of the maps in the table are $\{n,st\}$. The choice $n=6$, $r=1$ gives the familiar Hamiltonian orientably-regular and reflexible embedding of $K_{3,3}$ on a torus, shown in Figure~\ref{fig:hm}.

\section*{Acknowledgements}
This work acknowledges support from the National Natural Science Foundation of China (No. 12101535, 12671419) and Shandong Provincial Natural Science Foundation (No. ZR2026MS0034). The authors also acknowledge support from APVV Research Grants 22-0005 and 23-0076, and from VEGA Research Grants 1/0069/23 and 1/0011/25.

\section*{Data availability}
No data was used for the research described in the article.

\end{document}